\documentclass{article}

\usepackage{quartics-layout}
\PassOptionsToPackage{section}{placeins}
\usepackage{quartics}

\usepackage[
	style=alphabetic,
	giveninits=true,
]{biblatex}
\title{The space of GIT-stable plane quartic curves: cohomology ring, natural maps and comparison with nodal quartics}
\author{Maksym Dolgikh \\ Institut f\"ur Mathematik, Freie Universit\"at Berlin}

\begin{document}

\maketitle

\begin{abstract}
	We consider three spaces associated with GIT-stable quartic curves in the complex projective plane, that is, with plane quartics that have at most nodes and cusps: the space of their equations, the space of the curves themselves, and their moduli space.
	We compute the rational cohomology ring of the space of curves, together with its mixed Hodge structure.
	We then determine explicitly the ring homomorphisms induced by the quotient maps between the three spaces, by the orbit maps of the general linear and the projective linear group, and by the inclusion of nodal quartics, whose cohomology was computed by Berdnikov, Gorinov and Konovalov.
	In contrast with smooth and nodal quartics, the orbit map reaches only one of the three generators of the cohomology of the general linear group, the one of degree five, and no division theorem holds.
	The cohomology ring of the moduli space of nodal quartics turns out to be the quotient of that of GIT-stable quartics by a single class of degree four.
\end{abstract}

\section{Introduction}
\label{sec:intro}

A class of plane curves of a given degree that is invariant under projective transformations gives rise to three spaces: the space of equations of such curves, the space of the curves themselves, and the moduli space of such curves up to projective equivalence.
The second is the quotient of the first by the group $ \C^{\times} $ of scalars, and the third is the quotient of the first by $ \GL_3(\C) $, or of the second by $ \PGL_3(\C) $.
A natural question is how the rational cohomology of the three spaces, and of the groups that act on them, is related.

For smooth curves, and more generally for smooth hypersurfaces of degree at least three, the relation is as simple as it could be.
The orbit map from the general linear group to the space of equations is surjective in rational cohomology, and as a consequence the cohomology of the space of equations is the tensor product of the cohomology of the group and the cohomology of the moduli space \cite{PetSte03}.
Results of this kind are known as division theorems \cite{Gor05b}.

For nodal hypersurfaces of degree at least three in $ \C P^n $, $ n > 1 $, plane cubics excepted, N. Konovalov proved a division theorem for the group $ \SL_{n+1}(\C) $ \cite{Kon22}.
For nodal plane quartics the cohomology of all three spaces and the orbit maps were computed by Berdnikov, Gorinov and Konovalov \cite{BerGorKon23}.

In this paper we consider GIT-stable quartic curves in $ \C P^2 $, which are the plane quartics with at most ordinary nodes and ordinary cusps as singularities.
Here the situation is different.
By \cite[Theorem A]{Dol1}, the cohomology of the space of equations of such quartics is zero in degree $ 3 $.
So the generator of degree $ 3 $ of $ H^*(\SL_3(\C)) $ is not in the image of the orbit map, and there is no division theorem, neither for $ \GL_3(\C) $ nor for $ \SL_3(\C) $, even though all stabilisers are finite and the quotient of this space by $ \GL_3(\C) $ is a geometric quotient \cite[Appendix A]{BerGorKon23}.

The cohomology ring of each of the three spaces, as well as each map between them, therefore has to be determined separately.
The cohomology of the space of equations and the cohomology ring of the moduli space are computed in the papers \cite{Dol1, Dol2}.
In this paper we compute the cohomology ring of the space of GIT-stable quartic curves, and determine the ring homomorphisms induced by the quotient maps between the three spaces, by the orbit maps, and by the inclusion of nodal quartics into GIT-stable quartics.

Let $ \Pi = \C[x_0,x_1,x_2]_4 $ denote the $15$-dimensional complex vector space of homogeneous polynomials of degree $4$.
By \cite[Proposition 4.2]{mfk94}, a quartic in $\C P^2$ is \emph{not} GIT-stable if and only if it has a triple point or a tacnode.

\begin{definition}
	Let $ Q = \V(F) \subset \C P^2 $ be a curve corresponding to a polynomial $ F $, and let $ p \in \C P^2 $ be a point.
	\begin{itemize}[leftmargin=*]

		\item The point $ p \in \C P^2 $ is an \emph{$ m $-point} if in an affine chart centred at $ p $, the homogeneous components $ F_k $ of $ F $ of degree $ k $ are zero for all $ k < m $.

		\item A line $ l = \V(L) \subset \C P^2 $ is an \emph{$ m $-fold tangent at $ p $} if in an affine chart centred at $ p $, the homogeneous components $ F_k $ of $ F $ of degree $ k $ are multiples of $ L $ for all $ k < m $.

		\item A \emph{cusp} is a double point of a curve with only one $3$-fold tangent line, i.e. a point whose projective tangent cone consists of a single point.
		A \emph{(classical) tacnode} is a cusp whose $3$-fold tangent is also a $4$-fold tangent.
	\end{itemize}
\end{definition}

Let $\Sigma \subset \Pi$ be the discriminant consisting of polynomials corresponding to quartics with a triple point or a tacnode, and set
\begin{equation*}
	\UU \coloneq \Pi \setminus \Sigma .
\end{equation*}
Thus $ \UU $ is the space of equations of GIT-stable quartic curves.
The group $\GL_3(\C)$ acts on $\UU$ by linear changes of coordinates in $\C^3$, and $\C^{\times}$ acts by scalar multiplication of equations.
The three spaces of this paper are the following.
\begin{itemize}
	\item The space $\UU$ of equations of GIT-stable quartic curves,
	\item The space $\UU/\C^{\times}$ of GIT-stable quartic curves themselves,
	\item The corresponding moduli space $ \UU/\GL_3(\C) = (\UU/\C^{\times})/\PGL_3(\C) $.
\end{itemize}

For a space $ X $, we denote by $ H^*(X) $ its rational singular cohomology, and by $ \overline H_*(X) $ its Borel--Moore homology.
Let $\Q(w)$ denote Tate mixed Hodge structure on $\Q$ of weight $-2w$.

Our first result is the cohomology ring of the space of curves, together with its mixed Hodge structure.
\begin{alphatheorem}[\autoref{thm:cohom_sp_curves}, \autoref{thm:curves_mult}]
	\label{thm:intro_c}
	The singular cohomology $ H^*(\UU / \C^{\times}) $ of the space $ \UU / \C^{\times} $ of GIT-stable quartic curves can be described as follows.
	\begin{enumerate}[(1), leftmargin=*]
		\item As a graded vector space, together with its mixed Hodge structure, $ H^*(\UU / \C^{\times}) $ is given by the table below.
		\begin{equation*}
			\resizebox{0.95\textwidth}{!}{$
				\begin{array}{c|ccccccccc}
					n                    & 0     & 2      & 4      & 7                 & 9                 & 11                & 12     & 14                & 16     \\ \hline
					H^n(\UU / \C^{\times}) & \Q(0) & \Q(-1) & \Q(-2) & \Q(-4)^{\oplus 2} & \Q(-5)^{\oplus 3} & \Q(-6)^{\oplus 2} & \Q(-7) & \Q(-8)^{\oplus 2} & \Q(-9)
				\end{array}
			$}
		\end{equation*}
		\item As a ring, $ H^*(\UU / \C^{\times}) $ is generated by classes
		\begin{equation*}
			a \in H^2, \quad k_7, k' \in H^7, \quad l_9 \in H^9, \quad k_{12} \in H^{12}, \quad l_{14} \in H^{14} ,
		\end{equation*}
		with the only non-trivial products given by:
		\begin{gather*}
			a^2,\quad a k_{7} = k_{7} a,\quad a k' = k' a,\quad a^2 k_{7} = k_{7} a^2,\quad a^2 k' = k' a^2,\\
			k_7 k' = a k_{12} = k_{12} a = -k' k_7,\quad a^2 k_{12} = k_{12} a^2,\\
			(a k_7) k' = k_7 (a k') = a^2 k_{12} = -(a k') k_7 = -k' (a k_7) .
		\end{gather*}
		Moreover, the classes
		\begin{equation*}
			l_9, ak_7, ak' \in H^{9},\quad a^2k_7, a^2k' \in H^{11},\quad ak_{12}, l_{14} \in H^{14}
		\end{equation*}
		are linearly independent.
	\end{enumerate}
\end{alphatheorem}

The space $ \UU / \C^{\times} $ is the complement of the projectivisation $ \PP\Sigma $ of the discriminant in the projective space $ \PP^{14} $ of all plane quartic curves.
Since $ \Sigma $ has complex codimension three, the cohomology of $ \UU / \C^{\times} $ agrees with that of $ \PP^{14} $ in degrees up to $ 4 $, so that $ a $ is a non-zero multiple of the hyperplane class.
The cube of the hyperplane class is a multiple of the fundamental class of $ \PP\Sigma $, which is why $ a^3 = 0 $.

To describe how this ring is related to the cohomology rings of the other two spaces and of the group $ \GL_3(\C) $, we need names for the generators of these three rings:
\begin{equation*}\begin{alignedat}{2}
	& H^*(\UU/\GL_3(\C)) && \text{ is generated by } \quad s_1 \in H^2, \quad s_2 \in H^4, \quad s_3 \in H^6 , \\
	& H^*(\UU) && \text{ is generated by } \quad x \in H^5, \quad y, y' \in H^7, \quad z \in H^9, \quad t \in H^{10}, \quad e \in H^{12} , \\
	& H^*(\GL_3(\C)) && \text{ is generated by } \quad \xi_1 \in H^1, \quad \xi_3 \in H^3, \quad \xi_5 \in H^5 .
\end{alignedat}\end{equation*}
The first two rings are computed in \cite[Theorems A and B]{Dol2}, and both theorems are restated in full below, as \autoref{thm:cohom_ring_moduli} and \autoref{thm:eqs_mult}.
The third ring is the exterior algebra on its three generators.

The spaces and the maps that we consider form the commutative diagram
\begin{equation*}
	\begin{tikzcd}
		\GL_3(\C) \arrow[r] \arrow[d] & \UU \arrow[d] & \UU^{nod} \arrow[l, hook'] \arrow[d] \\
		\PGL_3(\C) \arrow[r] & \UU/\C^{\times} \arrow[d] & \UU^{nod}/\C^{\times} \arrow[l, hook'] \arrow[d] \\
		& \UU/\GL_3(\C) & \UU^{nod}/\GL_3(\C) \arrow[l, hook']
	\end{tikzcd}
\end{equation*}
in which the vertical maps are quotient maps, the two horizontal maps on the left are orbit maps, and the right-hand column consists of the corresponding spaces for nodal quartics, which are introduced below.
Our second result describes the homomorphisms induced by the quotient maps of the middle column and by the two orbit maps.

\begin{alphatheorem}
	\label{thm:intro_maps}
	The quotient maps between $ \UU $, $ \UU / \C^{\times} $ and $ \UU / \GL_3(\C) $ and the orbit maps induce the following homomorphisms of cohomology rings.
	\begin{enumerate}[label=(\arabic*), ref=\thealphatheorem(\arabic*), leftmargin=*]
		\item \label{thm:intro_d}
		(\autoref{thm:maps_curve_to_equations})
		Under the natural map $ H^*(\UU / \C^{\times}) \to H^*(\UU) $, the generators of the ring $ H^*(\UU / \C^{\times}) $ map as follows, possibly after a change of basis in the target that preserves the multiplication table and leaves the class $ x $ of part (3) unchanged:
		\begin{equation*}
			a \mapsto 0,\quad k_7 \mapsto y,\quad k' \mapsto y',\quad l_9 \mapsto z,\quad k_{12} \mapsto e,\quad l_{14} \mapsto xz .
		\end{equation*}

		\item \label{thm:intro_e}
		(\autoref{thm:map_moduli_curves})
		Under the natural map $ H^*((\UU / \C^{\times}) / \PGL_3(\C)) \to H^*(\UU / \C^{\times}) $, the generators of the ring $ H^*((\UU / \C^{\times}) / \PGL_3(\C)) = H^*(\UU / \GL_3(\C)) $ map as follows:
		\begin{equation*}
			s_1 \mapsto a,\quad s_2 \mapsto \frac{1}{3} a^2 .
		\end{equation*}

		\item \label{thm:intro_f}
		(\autoref{thm:map_orbit_gl})
		Under the orbit map $ H^*(\UU) \to H^*(\GL_3(\C)) $, the generators of the ring $ H^*(\UU) $ map as follows:
		\begin{equation*}
			x \mapsto \xi_5,\quad y, y', z, t, e \mapsto 0 .
		\end{equation*}

		\item \label{thm:intro_g}
		(\autoref{thm:map_orbit_pgl})
		The orbit map $ H^*(\UU / \C^{\times}) \to H^*(\PGL_3(\C)) $ is non-zero only on $ H^0 $.
	\end{enumerate}
\end{alphatheorem}

Parts (3) and (4) show how far GIT-stable quartics are from a division theorem.
Since $ H^*(\UU) $ vanishes in degrees $ 1 $ and $ 3 $, the generators $ \xi_1 $ and $ \xi_3 $ cannot be in the image of the orbit map, and part (3) shows that $ \xi_5 $ is.

A quartic in $ \C P^2 $ is \emph{nodal} if all its singularities are Morse, that is, if locally at each singular point it is analytically equivalent to the union of two distinct lines.
Let $ \UU^{nod} \subset \Pi $ be the space of equations of nodal quartics, and let \mbox{$ M^{nod} \coloneq \UU^{nod}/\GL_3(\C) $} be their moduli space.
The cohomology rings of the three spaces of nodal quartics \cite[Section 4]{BerGorKon23} are restated as \autoref{thm:bgk_results}.
Here we only need names for the generators:
\begin{equation*}\begin{alignedat}{2}
	& H^*(M^{nod}) && \text{ is generated by } \quad a \in H^2 , \\
	& H^*(\UU^{nod}) && \text{ is generated by } \quad z_3 \in H^3, \quad z'_5 \in H^5, \quad z'_7 \in H^7 , \\
	& H^*(\UU^{nod}/\C^{\times}) && \text{ is generated by } \quad a' \in H^2, \quad z_5 \in H^5, \quad z_7 \in H^7 .
\end{alignedat}\end{equation*}
The class $ a' $ is the image of $ a $, and the classes $ z_5 $ and $ z_7 $ map to $ z'_5 $ and $ z'_7 $ under the quotient map.
From here on the letter $ a $ stands for two classes, the generator of $ H^2(\UU / \C^{\times}) $ of \autoref{thm:intro_c} and the generator of $ H^2(M^{nod}) $, and the ring in question tells which one is meant.

Let us denote $ \UU^{st} \coloneq \UU $ and $ M^{st} \coloneq \UU^{st}/\GL_3(\C) $ for clarity.
By definition, there is an inclusion $ \UU^{nod} \to \UU^{st} $, which induces the maps $ \UU^{nod}/ \C^{\times} \to \UU^{st} / \C^{\times} $ and $ M^{nod} \to M^{st} $.
Our goal is to determine the induced homomorphisms on cohomology rings.
This is our third result, and its first part is key to the other two.

\begin{alphatheorem}
	\label{thm:intro_nodal}
	The inclusion of nodal quartics into GIT-stable quartics induces the following homomorphisms of cohomology rings.
	\begin{enumerate}[label=(\arabic*), ref=\thealphatheorem(\arabic*), leftmargin=*]
		\item \label{thm:intro_i}
		(\autoref{thm:key_map})
		The ring $  H^*(M^{nod}) $ is a quotient ring of $ H^*(M^{st}) $, and under the natural quotient map $ H^*(M^{st}) \to H^*(M^{nod}) $, the generators of the ring $ H^*(M^{st}) $ map as follows:
		\begin{equation*}
			s_1 \mapsto a,\quad s_2 \mapsto 3 a^2, \quad s_3 \mapsto \frac{45}{7} a^3 .
		\end{equation*}

		\item \label{thm:intro_j}
		(\autoref{thm:map_eqs})
		Under the natural map $ H^*( \UU^{st} ) \to H^*( \UU^{nod} ) $, the generators of the ring $ H^*(\UU^{st}) $ map as follows, possibly after rescaling each generator other than the class $ x $ of Theorem~\ref{thm:intro_f}:
		\begin{equation*}
			x \mapsto z'_5,\quad y \mapsto z'_7 ,\quad y' \mapsto 0 ,\quad z \mapsto 0 ,\quad t \mapsto z_3 z'_7 ,\quad e \mapsto z'_5 z'_7 .
		\end{equation*}

		\item \label{thm:intro_k}
		(\autoref{thm:map_curves})
		Under the natural map $ H^*( \UU^{st}/ \C^{\times} ) \to H^*( \UU^{nod}/ \C^{\times} ) $, the generators of the ring $ H^*(\UU^{st}/ \C^{\times}) $ map as follows, possibly after a change of basis in the domain that preserves the multiplication table:
		\begin{equation*}
			a \mapsto a',\quad k_7 \mapsto z_7,\quad k' \mapsto a'z_5,\quad l_9 \mapsto a'z_7,\quad k_{12} \mapsto z_7z_5,\quad l_{14} \mapsto a'z_7z_5 .
		\end{equation*}
	\end{enumerate}
\end{alphatheorem}

By part (1), the ring $ H^*(M^{nod}) $ is the quotient of $ H^*(M^{st}) $ by the single class $ 3s_1^2 - s_2 $.
This class has a geometric meaning.
Up to a non-zero factor, it is the $ \GL_3(\C) $-equivariant fundamental class of the locus of quartics that are not nodal, a general member of which has a single cusp.
Accordingly, its restriction to the scalar matrices recovers the degree of this locus in $ \PP^{14} $, which is $ 72 $, the classical number of plane quartics with a cusp through twelve general points \cite[Table 1]{Zin05}.
By part (2), of the generators of $ H^*(\UU^{st}) $, the classes $ y' $ and $ z $ vanish on nodal quartics, while $ t $ and $ e $ become products.

Let us place smooth, nodal and GIT-stable plane quartics side by side.
From each class to the next, the discriminant that is removed from $ \Pi $ gets smaller: its complex codimension is $ 1 $, $ 2 $ and $ 3 $ respectively.
The Poincar\'e polynomials of the three spaces of equations are
\begin{equation*}\begin{alignedat}{2}
	& \text{smooth:} && (1+t)(1+t^3)(1+t^5)(1+t^6) , \\
	& \text{nodal:} && (1+t^3)(1+t^5)(1+t^7) , \\
	& \text{GIT-stable:} \quad && 1+t^5+2t^7+t^9+t^{10}+3t^{12}+t^{14}+t^{15}+t^{17} ,
\end{alignedat}\end{equation*}
by \cite{Vass99, PetSte03}, \cite{BerGorKon23} and \cite{Dol1} respectively.

The orbit map of the space of equations reaches fewer generators of $ H^*(\GL_3(\C)) $ from each class to the next.
For smooth quartics it reaches $ \xi_1 $, $ \xi_3 $ and $ \xi_5 $, and the division theorem holds for $ \GL_3(\C) $ \cite{PetSte03}.
For nodal quartics it reaches $ \xi_3 $ and $ \xi_5 $ \cite[Theorem 2]{BerGorKon23}, and the division theorem holds for $ \SL_3(\C) $ \cite{Kon22}.
For GIT-stable quartics it reaches only $ \xi_5 $, and there is no division theorem.

This is the third of three papers.
In \cite{Dol1} we compute the graded vector space $ H^*(\UU) $ and its mixed Hodge structure by the method of conical resolutions.
In \cite{Dol2} we determine the cohomology ring of the moduli space $ \UU/\GL_3(\C) $, and then the ring structure of $ H^*(\UU) $.
Related work is discussed in the introductions of these two papers: the method of conical resolutions and its applications in \cite{Dol1}, and the neighbouring moduli spaces of curves and the Chow rings of stacks of plane curves in \cite{Dol2}.
The three papers are based on the author's PhD thesis, written at Freie Universit\"at Berlin.
The present paper can be read on its own: what is used from \cite{Dol1} and \cite{Dol2} is restated where it is needed.

\subsection*{Strategy of the proofs}

In \autoref{sec:computing_ring_curves} we establish \autoref{thm:intro_c} using the Leray spectral sequence of the quotient map \mbox{$ \UU / \C^{\times} \to (\UU / \C^{\times})/\PGL_3(\C) $}.
The key step here is \autoref{thm:big_comm_diag_of_fibs}, where we construct a sequence of morphisms of spectral sequences, which simplifies the computation of differentials.
The limiting term of the spectral sequence is given in \autoref{table:IIE_inf_gens}.
The same spectral sequence is also used to prove Theorem~\ref{thm:intro_e} and Theorem~\ref{thm:intro_g} in \autoref{sec:maps}.
This spectral sequence is combined with \autoref{lem:cohom_base_vs_totsp} in the case of Theorem~\ref{thm:intro_e}.

Applying \autoref{lem:cohom_base_vs_totsp} to the Leray spectral sequence of the quotient map $ \UU \to \UU / \C^{\times} $ gives us Theorem~\ref{thm:intro_d}.
Theorem~\ref{thm:intro_f} follows from the Leray spectral sequence of the quotient map $ \UU \to \UU / \GL_3(\C) $, whose limiting term is computed in \cite{Dol2} and recalled in \autoref{table:GE_inf_gens}.

Finally, to prove Theorem~\ref{thm:intro_i}, we show that both $ H^*(M^{st}) $ and $ H^*(M^{nod}) $ can be expressed as quotients of the ring \mbox{$ H^*(\BGL_3(\C)) = \Q[s_1, s_2, s_3] $}, and compute the relations for each.
This result, in turn, allows us to prove Theorem~\ref{thm:intro_j} using the natural morphism between Leray spectral sequences corresponding to the quotient maps $ \UU^{st} \to M^{st} $ and $ \UU^{nod} \to M^{nod} $.
Theorem~\ref{thm:intro_k} is proved using the same argument.

\section{Cohomology ring of the space of curves \texorpdfstring{$ \UU / \C^{\times} $}{}}
\label{sec:computing_ring_curves}

We compute the cohomology ring $ H^*(\UU / \C^{\times}) $ using the Leray spectral sequence associated with the quotient map
\[
\PGL_3(\C) \to \UU/\C^{\times} \to (\UU/\C^{\times})/\PGL_3(\C) .
\]
A direct analysis of this spectral sequence is complicated.
Instead, we relate it to a simpler spectral sequence via a sequence of morphisms of fibre bundles.
This enables us to determine the differentials indirectly.

The strategy is as follows.
In \autoref{sec:constr_maps_of_fibrs} we construct a comparison diagram of fibrations.
In \autoref{sec:explicit_maps} we describe the induced maps on cohomology.
In \autoref{sec:dif_and_limit} we compute the differentials and identify the limit.
Finally, in \autoref{sec:curves_multiplication} we recover the ring structure from the multiplicative structure of the spectral sequence.

Our starting point is the cohomology ring of the moduli space $ \UU/\GL_3(\C) = (\UU/\C^{\times})/\PGL_3(\C) $.
\begin{theorem}[{\cite[Theorem~A]{Dol2}}]\label{thm:cohom_ring_moduli}
	The singular cohomology $ H^*( \UU/\GL_3(\C)) $ of the moduli space $  \UU/\GL_3(\C) $ can be described as follows.
	\begin{enumerate}[(1), leftmargin=*]
		\item As a graded vector space, together with its mixed Hodge structure, $ H^*( \UU/\GL_3(\C)) $ is given by the table below.
		\begin{equation*}
			{
				\begin{array}{c|ccccc}
					n                 & 0     & 2      & 4                 & 6                 & 8      \\ \hline
					H^n( \UU/\GL_3(\C)) & \Q(0) & \Q(-1) & \Q(-2)^{\oplus 2} & \Q(-3)^{\oplus 2} & \Q(-4)
				\end{array}
			}
		\end{equation*}
		\item As a ring, $ H^*( \UU/\GL_3(\C)) = \Q[s_1, s_2, s_3] / I $, where $ s_i \in H^{2i} $, and the relations $ I $ are given by
		\begin{gather*}
			0 = 72s_1^3 - 39s_1s_2 + 7s_3 \in H^6, \\
			0 = s_1^4 - \frac{25}{369}s_2^2 = s_1^2s_2 - \frac{17}{123}s_2^2 = s_1s_3-\frac{3}{41}s_2^2 \in H^8, \\
			0 = s_1s_2^2 \in H^{10} .
		\end{gather*}
	\end{enumerate}
\end{theorem}

\subsection{Reducing the problem via a diagram of fibrations}\label{sec:constr_maps_of_fibrs}

The key step is to replace the original spectral sequence by a more tractable one.
This is accomplished by adjoining the quotient morphism to a larger commutative diagram of fibre bundles, whose associated spectral sequences are related by natural morphisms.
In particular, this reduces the problem of computing differentials in the original spectral sequence to computing them in a simpler spectral sequence.

\begin{theorem}\label{thm:big_comm_diag_of_fibs}
	There is a commutative diagram
	\begin{equation*}
		\begin{tikzcd}
			\PGL_3(\C) \arrow[r]                                      & \UU/\C^{\times} \arrow[r]                                                           & (\UU/\C^{\times})/\PGL_3(\C)                                        & (I)                     \\
			\PGL_3(\C) \arrow[r] \arrow[ddd, bend right=54] \arrow[u] & \UU/\C^{\times} \times \EPGL_3(\C) \arrow[r] \arrow[ddd, dashed, bend left=54] \arrow[u] & (\UU/\C^{\times})_{\hPGL_3(\C)} \arrow[ddd, bend left=54] \arrow[u] & (II) \arrow[u]           \\
			\GL_3(\C) \arrow[r] \arrow[d] \arrow[u]                   & \UU \times \EGL_3(\C) \arrow[u] \arrow[d] \arrow[r]                                              & \UU_{\hGL_3(\C)} \arrow[u] \arrow[d]                                        & (III) \arrow[d] \arrow[u] \\
			\GL_3(\C) \arrow[r] \arrow[d]                             & \EGL_3(\C) \arrow[r] \arrow[d]                                                                 & \BGL_3(\C) \arrow[d]                                                      & (IV) \arrow[d]           \\
			\PGL_3(\C) \arrow[r]                                      & \EPGL_3(\C) \arrow[r]                                                                          & \BPGL_3(\C)                                                               & (V)
		\end{tikzcd}
	\end{equation*}
	that defines maps of the fibre bundles corresponding to rows $(II)$ -- $(V)$.
\end{theorem}

The following lemma shows that the quotient maps in $(II)$ and $(III)$ are fibrations.
This will be used later.

\begin{lemma}
	Let topological group $ G $ act continuously on $ X $ and $ Y $, and suppose that the action on $ X $ is free.
	If $ X \to X / G $ is a locally trivial fibration, then $ X \times Y \to (X \times Y) / G $ is also a locally trivial fibration, where the action on the product $ X \times Y $ is induced by the actions on $ X $ and $ Y $.
\end{lemma}
See \autoref{lem:prod_fibn} for the proof.

Together with \mbox{\cite[Corollary A.1]{BerGorKon23}}, the spectral sequence associated with the quotient map $(I)$ yields the desired cohomology.
The spectral sequence corresponding to $(V)$ is particularly simple, since the total space $ \EPGL_3(\C) $ is contractible.
The intermediate fibre bundles \mbox{$(II)$ -- $(IV)$} allow us to relate the two and compute the cohomology ring $ H^*(\UU / \C^{\times}) $.

The action of $ \PGL_3(\C) $ on $ \UU/\C^{\times} $ is not free.
For example, the Klein quartic $ x^3 y + y^3 z + z^3 x $ and the Fermat quartic $ x^4 + y^4 + z^4 $ are GIT-stable and have non-trivial groups of projective automorphisms.
However, all of the action's stabilisers are finite, which is exactly the hypothesis under which \mbox{\cite[Corollary A.1]{BerGorKon23}} was applied to $(I)$ above.
Finiteness is all that is needed here: by \mbox{\cite[Proposition A.4]{BerGorKon23}} the map of base spaces in $ (II) \to (I) $ induces an isomorphism in rational cohomology, the map of total spaces is a homotopy equivalence, the map of fibres is the identity, and the second pages of both spectral sequences are the tensor products of their $ \nth{0} $ rows and columns.
Hence the induced morphism of spectral sequences is an isomorphism from the second page onwards.
Thus, we may work with the spectral sequence of $(II)$ instead of that of $(I)$ to obtain the ring $ H^*(\UU/\C^{\times}) $.

Since \mbox{$ \UU / \GL_3(\C) = (\UU / \C^{\times}) / (\GL_3(\C) / \C^{\times}) $} and $ \GL_3(\C) / \C^{\times} = \PGL_3(\C) $, the map of base spaces in $ (III) \to (II) $ induces an isomorphism on cohomology.

The following lemmas provide general tools for constructing morphisms of fibre bundles and the induced maps of spectral sequences, which we use in the proof of \autoref{thm:big_comm_diag_of_fibs}.

The first lemma allows one to construct morphisms between quotient fibrations from equivariant maps of total spaces.
In particular, it ensures that the vertical maps in the diagram induce morphisms of spectral sequences.

\begin{lemma}
	Let $ X $ and $ Y $ be spaces equipped with free right actions of connected groups $ G $ and $ H $, respectively, and let $ X \to X / G $ and $ Y \to Y/H $ be locally trivial fibrations.
	Let $ F \colon X \to Y $ be equivariant with respect to a group homomorphism $ \alpha \colon G \to H $, i.e. $ F(xg)=F(x)\alpha(g) $.

	Then $ F $ is a morphism of fibre bundles
	\begin{equation*}
		\begin{tikzcd}
			G \arrow[d] \arrow[r] & X \arrow[d] \arrow[r] & X/G \arrow[d, dashed] \\
			H \arrow[r]           & Y \arrow[r]           & Y/H
		\end{tikzcd}
	\end{equation*}
	and $ F $ induces a morphism of Leray spectral sequences corresponding to the fibrations.
\end{lemma}

In our setting, the actions in each of the fibre bundles $ (II)$ -- $(V) $ satisfy the conditions of the lemma.

While the previous lemma constructs morphisms of fibre bundles from equivariant maps, the following lemma guarantees the existence of such equivariant maps in the case of classifying spaces.
Together, they allow us to construct the required sequence of maps in a systematic way.

\begin{lemma}
	Let $ \alpha \colon G \to H $ be a group homomorphism.
	Then there exist models $ X \coloneq EG$, \mbox{$Y \coloneq EH $} and a map $ F \colon X \to Y $ such that $ F $ is a morphism of (right) $ G $-spaces and is equivariant with respect to $ \alpha $.
	Moreover, the maps on the fibres correspond to the homomorphism $ \alpha $, and the induced map of the cohomology rings of the fibres is well-defined, assuming that $ G $ and $ H $ are both path-connected.
\end{lemma}

\begin{proof}{\it (\autoref{thm:big_comm_diag_of_fibs})}

	For $ (III) \to (IV) $ and $ (II) \to (V) $, the maps of total spaces are just projections.

	For $ (IV) \to (V) $ the map of total spaces
	\begin{tikzcd}
		\EGL_3(\C) \arrow[r] & \EPGL_3(\C)
	\end{tikzcd}
	is obtained as follows:

	Let $ \widetilde{\BGL_3(\C)} $ be some classifying space for $ \GL_3(\C) $.
	Let $ \widetilde{\EGL_3(\C)} $ be the corresponding universal bundle.
	Consider the product $ \widetilde{\EGL_3(\C)} \times \EPGL_3(\C) $ with diagonal action of $ \GL_3(\C) $, where the action on $ \EPGL_3(\C) $ is via composition of the quotient map $ \GL_3(\C) \to \PGL_3(\C) $ and the action of $ \PGL_3(\C) $.
	As the action of $ \GL_3(\C) $ on $ \EGL_3(\C) $ is free, the diagonal action is free.
	It is also proper.
	The product is also weakly contractible.
	Thus $ \EGL_3(\C) = \widetilde{\EGL_3(\C)} \times \EPGL_3(\C) $ is the universal bundle over a classifying space
	\[
	\BGL_3(\C) = (\widetilde{\EGL_3(\C)} \times \EPGL_3(\C)) / \GL_3(\C) = \widetilde{\BGL_3(\C)} \times \BPGL_3(\C) .
	\]

	Now, the map $ \widetilde{\EGL_3(\C)} \times \EPGL_3(\C) = \EGL_3(\C) \to \EPGL_3(\C) $ is just a projection to the second factor.
	It commutes with the group homomorphism by construction.

	For $ (III) \to (II) $, the map of total spaces
	\begin{tikzcd}
		\UU \times \EGL_3(\C) \arrow[r, two heads] & \UU/\C^{\times} \times \EPGL_3(\C)
	\end{tikzcd}
	is the product of quotient map with the projection constructed above.
\end{proof}

\subsection{Induced maps on cohomology and spectral sequences}\label{sec:explicit_maps}

\subsubsection{Maps of the cohomology of the fibre}

\begin{proposition}\label{prop:pgl_cohom}
	The ring $ H^*(\PGL_3(\C)) = \Lambda[\zeta_3, \zeta_5] $ can be identified via a natural morphism with the subring \mbox{$ \Lambda[\xi_3, \xi_5] \subset H^*(\GL_3(\C)) = \Lambda[\xi_1, \xi_3, \xi_5] $}.
\end{proposition}

\begin{proof}
	Consider the commutative diagram
	\begin{equation*}
		\begin{tikzcd}
			\SL_3(\C) \arrow["f", rd] \arrow[rr] &                 & \PGL_3(\C) \\
			& \GL_3(\C) \arrow["g", ru] &
		\end{tikzcd}
	\end{equation*}
	It induces the commutative diagram
	\begin{equation*}
		\begin{tikzcd}
			H^*(\SL_3(\C)) &                      & H^*(\PGL_3(\C)) \arrow["g^*", ld] \arrow[ll] \\
			& H^*(\GL_3(\C)) \arrow["f^*", lu] &
		\end{tikzcd}
	\end{equation*}
	Since $ \C $ is algebraically closed, the groups $ \PGL_3(\C) $ and $ \PSL_3(\C) $ are isomorphic.
	We let \mbox{$ \mu_3 \coloneq \left\{ \lambda \in \C \mid \lambda^3 = 1 \right\} $} denote the group of $ \nth{3} $ roots of unity in $ \C$.
	Since $ \PSL_3(\C) = \SL_3(\C) / \mu_3 $, the isomorphism $ H^*(\SL_3(\C) / \mu_3) \to H^*(\SL_3(\C))^{\mu_3} $ yields the desired injection.
	This uses the fact that the coefficient ring is $ \Q $, so that the order of $ \mu_3 $ is invertible.

	By commutativity, the map on the right is therefore injective.
	\begin{equation*}
		\begin{tikzcd}
			H^*(\PGL_3(\C)) \arrow[r, "g^*", hook] \arrow[d, Rightarrow, no head] & H^*(\GL_3(\C)) \arrow[d, Rightarrow, no head] \\
			{\Lambda[\zeta_3, \zeta_5]} \arrow[r, hook]                      & {\Lambda[\xi_1, \xi_3, \xi_5]}
		\end{tikzcd}
	\end{equation*}
	As $ g^* $ is induced by a continuous map, it is a graded ring morphism.
	Hence $ \zeta_i $ maps to a non-zero scalar multiple of $ \xi_i $, since degree is preserved.
\end{proof}

\begin{remark}
	For the bottom left map, there is a diffeomorphism \mbox{$ \GL_n(\C) = \SL_n(\C) \times \C^{\times} $}.
	For example, consider the map \mbox{$ \GL_n(\C) \to \SL_n(\C) \times \C^{\times} \colon A \mapsto (A \cdot \diag(\det A^{-1}, 1, \ldots, 1), \det A) $}.
	It has an inverse $ (B, x) \mapsto B \cdot \diag(x, 1, \ldots, 1) $.
	From this and the K\"unneth formula, we get that the left map is a surjection.
\end{remark}

\subsubsection{Maps of the cohomology of the base}

We now analyse the induced map on the base spaces.

Consider the commutative square induced from the diagram in \autoref{thm:big_comm_diag_of_fibs}:
\begin{equation*}
	\begin{tikzcd}
		H^*(\UU_{\hGL_3(\C)}) \arrow[dd, "\gamma^{-1}"]      &  & H^*(\BGL_3(\C)) \arrow[ll, "\beta"]             \\
		&  &                                        \\
		H^*( (\UU/\C^{\times})_{\hPGL_3(\C)} ) &  & H^*(\BPGL_3(\C)) \arrow[uu, "\alpha"] \arrow[ll]
	\end{tikzcd}
\end{equation*}
Here, $ \gamma^{-1} $ denotes the inverse of the isomorphism $ \gamma \colon H^*( (\UU/\C^{\times})_{\hPGL_3(\C)} ) \to H^*(\UU_{\hGL_3(\C)}) $ induced by the natural map \mbox{$ \UU_{\hGL_3(\C)} \to (\UU/\C^{\times})_{\hPGL_3(\C)} $}.

The map $ \beta $ is the quotient map
\begin{equation*}
	\begin{tikzcd}
		H^*(\UU/ \GL_3(\C)) = H^*(\UU_{\hGL_3(\C)}) & {H^*(\BGL_3(\C)) = \Q[s_1, s_2, s_3]} \arrow[l] .
	\end{tikzcd}
\end{equation*}
This follows from the spectral sequence associated with $ \UU \to \UU_{\hGL_3(\C)} \to \BGL_3(\C) $, where the above map corresponds to factorisation in the $ \nth{0}$ row.
Explicitly, the cohomology of $ \UU_{\hGL_3(\C)} $ is the $ \nth{0}$ row modulo the images of differentials, i.e. \mbox{$ H^*(\UU_{\hGL_3(\C)}) = H^*(\BGL_3(\C)) / \im(\dif) $}.

We now determine the map $ \alpha $.
This will allow us to describe the bottom map.

It is well known that the cohomology rings of the classifying spaces can be described in terms of the Weyl--invariant polynomials on the Lie algebra of a maximal torus as follows:
\begin{align*}
	H^*(\BGL_3(\C))  & = \Sym[ \mathfrak{t}^{*}_{\GL_3(\C)}(\Q) ]^{S_3} = \Q[s_1, s_2, s_3], \\
	H^*(\BPGL_3(\C)) & = \Sym[ \mathfrak{t}^{*}_{\PGL_3(\C)}(\Q) ]^{S_3} = \Q[t_2, t_3],
\end{align*}
where $ S_3 $ is the Weyl group in both cases.

The map $ \alpha $ can be computed explicitly at the level of invariant polynomials.

\begin{lemma}
	A polynomial $f(\varepsilon_0, \varepsilon_1, \varepsilon_2) \in H^*(\BGL_3(\C)) $ is in the image of $ H^*(\BPGL_3(\C)) $ if and only if its directional derivative in direction $ (1,1,1) $ is zero.
\end{lemma}

We outline the idea of the construction.
For details, see \cite{BGG73} and \mbox{\cite[Chapter $3, \text{\textsection} 3, 2^{\circ}$]{OniVin11}}.

\begin{proof}
	The map $ \alpha $ is induced by the quotient map
	\begin{equation*}
		\begin{tikzcd}
			\GL_3(\C) \arrow[r] & \PGL_3(\C) ,
		\end{tikzcd}
	\end{equation*}
	which restricts to a map of maximal tori
	\begin{equation*}
		\begin{tikzcd}
			T \arrow[r] & T/\C^{\times} .
		\end{tikzcd}
	\end{equation*}
	This induces a map on the character groups of the maximal tori
	\begin{equation*}
		\begin{tikzcd}
			\hom (T/\C^{\times}, \C^{\times})  \arrow[r] & \hom (T, \C^{\times}) ,
		\end{tikzcd}
	\end{equation*}
	and hence, by differentiation of characters, the induced map
	\begin{equation*}
		\begin{tikzcd}
			\mathfrak{t}^{*}_{\PGL_3(\C)} = \hom (\mathfrak{t}/\C, \C) \arrow[r] & \hom (\mathfrak{t}, \C) = \mathfrak{t}^{*}_{\GL_3(\C)} ,
		\end{tikzcd}
	\end{equation*}
	where $ \mathfrak{t} $ and $ \mathfrak{t} / \C $ are the Lie algebras of $ T $ and $ T / \C^{\times} $, respectively.

	Passing to the corresponding $ \Q $-forms, then to the symmetric algebras, and finally taking invariants under the Weyl group $ S_3 $, we obtain the desired $ S_3 $-equivariant map:
	\begin{equation*}
		\begin{tikzcd}
			H^*(\BPGL_3(\C)) = \Sym[ \mathfrak{t}^{*}_{\PGL_3(\C)}(\Q) ]^{S_3} \arrow[r] & \Sym[ \mathfrak{t}^{*}_{\GL_3(\C)}(\Q) ]^{S_3} = H^*(\BGL_3(\C)) .
		\end{tikzcd}
	\end{equation*}
	To describe this map explicitly, a straightforward linear algebra argument shows that the image of $ \mathfrak{t}^{*}_{\PGL_3(\C)}(\Q) $ is the subspace $ \left\{ \sum a_i \varepsilon_i \mid \sum a_i = 0 \right\} = \langle \varepsilon_0 - \varepsilon_1, \varepsilon_1 - \varepsilon_2 \rangle $.

	After passing to the corresponding subalgebra of the symmetric algebra and taking invariants under the Weyl group, we see that the image of $ H^*(\BPGL_3(\C)) $ in $ H^*(\BGL_3(\C)) $ is precisely the subalgebra of symmetric polynomials independent of the direction $(1,1,1)$.
	That is, invariant under translations $(\varepsilon_0, \varepsilon_1, \varepsilon_2) \mapsto (\varepsilon_0+c, \varepsilon_1+c, \varepsilon_2+c)$.

	In terms of derivatives, a polynomial $f(\varepsilon_0, \varepsilon_1, \varepsilon_2)$ is in the image of $H^*(\BPGL_3(\C))$ if and only if \mbox{$\frac{\dif}{\dif c}f(\varepsilon_0+c, \varepsilon_1+c, \varepsilon_2+c)\mid_{c=0}$} is zero.
	By the chain rule, \mbox{$\partial f_{(1,1,1)} = \frac{\partial f}{\partial \varepsilon_0} + \frac{\partial f}{\partial \varepsilon_1} + \frac{\partial f}{\partial \varepsilon_2}$}.
	Thus, $f$ comes from $H^*(\BPGL_3(\C))$ if and only if $\partial f_{(1,1,1)}=0$.
\end{proof}

\begin{lemma}
	For a polynomial $f(\varepsilon_0, \varepsilon_1, \varepsilon_2) \in H^*(\BGL_3(\C)) $,
	\[
	\partial f_{(1,1,1)} = \frac{\partial f}{\partial \varepsilon_0} + \frac{\partial f}{\partial \varepsilon_1} + \frac{\partial f}{\partial \varepsilon_2} = 3 \frac{\partial f}{\partial s_1} + 2 s_1 \frac{\partial f}{\partial s_2} + s_2 \frac{\partial f}{\partial s_3} .
	\]
\end{lemma}

\begin{proof}
	By definition,
	\[
	\partial_{(1,1,1)} = \sum_{i=0}^{2} \frac{\partial}{\partial \varepsilon_i} .
	\]
	Compute
	\[
	\partial_{(1,1,1)} s_1 = 3,\quad \partial_{(1,1,1)} s_2 = 2(\varepsilon_0+\varepsilon_1+\varepsilon_2) = 2s_1, \quad \partial_{(1,1,1)} s_3 = \varepsilon_1\varepsilon_2 + \varepsilon_0\varepsilon_2 + \varepsilon_0\varepsilon_1 = s_2 .
	\]
	By the chain rule
	\[
	\partial_{(1,1,1)} f
	= \frac{\partial f}{\partial s_1} \cdot \partial_{(1,1,1)} s_1
	+ \frac{\partial f}{\partial s_2} \cdot \partial_{(1,1,1)} s_2
	+ \frac{\partial f}{\partial s_3} \cdot \partial_{(1,1,1)} s_3 ,
	\]
	we obtain
	\[
	\partial_{(1,1,1)} f
	= 3 \frac{\partial f}{\partial s_1} + 2 s_1 \frac{\partial f}{\partial s_2} + s_2 \frac{\partial f}{\partial s_3} .
	\]
\end{proof}

\begin{proposition}\label{thm:map_HBPGL_to_HBGL}
	Under the map \mbox{$ \alpha \colon H^*(\BPGL_3(\C)) \to H^*(\BGL_3(\C)) $}, up to some fixed non-zero constant factors, the images of the generators $ t_2 $ and $ t_3 $ of $ H^*(\BPGL_3(\C)) $ are $ s_1^2 - 3 s_2 $ and \mbox{$ 2 s_1^3 - 9s_1 s_2 + 27 s_3 $}, respectively.
\end{proposition}

\begin{proof}
	Case of degree $4$:

	Let $ f \in H^4(\BGL_3(\C)) = \langle s_1^2, s_2 \rangle  $.
	Then $ f = a s_1^2 + b s_2 $.
	If this polynomial lies in the image of \mbox{$ H^4(\BPGL_3(\C)) = \langle t_2 \rangle  $}, then its derivative in direction $ (1,1,1) $ is zero:
	\begin{equation*}
		0 = \partial f_{(1,1,1)} = 3(3a + b) s_1 .
	\end{equation*}
	The last expression is zero if and only if $ b = -3a $.
	Hence the image of $ \langle t_2\rangle  = H^4(\BPGL_3(\C)) $ is the subspace \mbox{$ \langle  s_1^2 - 3 s_2\rangle  \subset H^4(\BGL_3(\C)) = H^4(\UU / \GL_3(\C)) = H^4(\UU_{\hGL_3(\C)}) $}.

	Case of degree $6$:

	Let $ f \in H^6(\BGL_3(\C)) = \langle s_1^3, s_1s_2, s_3\rangle  $.
	Then $ f = a s_1^3 + b s_1 s_2 + c s_3 $.
	If this polynomial lies in the image of $ H^6(\BPGL_3(\C)) = \langle t_3\rangle  $, then its derivative in direction $ (1,1,1) $ is zero:
	\begin{equation*}
		0 = \partial f_{(1,1,1)} = (9a + 2b)s_1^2 + (3b+c)s_2 .
	\end{equation*}
	The last expression is zero if and only if $ b = -\frac{9}{2}a $ and $ c = -3b= \frac{27}{2}a $.

	Hence the image of $ \langle t_3\rangle  = H^6(\BPGL_3(\C)) $ is $ \langle 2s_1^3 - 9s_1s_2 + 27s_3\rangle  \subset H^6(\BGL_3(\C)) $.
	It remains non-zero after passing to the quotient $ H^6(\UU / \GL_3(\C)) = H^6(\UU_{\hGL_3(\C)}) $.
\end{proof}

Since $ t_2 $ and $ t_3 $ generate the algebra $ H^*(\BPGL_3(\C)) $, and the map $ \alpha $ is a morphism of graded algebras, this completely determines the image of $ \alpha $.

\subsection{Differentials and convergence of the spectral sequence}\label{sec:dif_and_limit}

By \autoref{thm:big_comm_diag_of_fibs}, the spectral sequence morphisms are induced by morphisms of fibre bundles \mbox{$ (II)$ -- $(V) $}.
We are interested in the morphism $ (II) \to (V) $.
On the level of second pages of spectral sequences, the cohomology of the fibre maps identically, and the cohomology of the base maps as described above: up to some fixed non-zero constants, $ t_2 \mapsto s_1^2 - 3 s_2 $ and \mbox{$ t_3 \mapsto [2s_1^3 - 9s_1s_2 + 27s_3] \coloneq 2s_1^3 - 9s_1s_2 + 27s_3 \mod 72s_1^3 - 39s_1s_2 + 7s_3 $}.

It remains to determine the differentials in the spectral sequence of $ (V) $, and then use functoriality to find the differentials in the spectral sequence of $ (II) $.

\begin{lemma}\label{lem:IIdif_formula}
	In the cohomological spectral sequence $ {}^{II}E_* $ of the fibre bundle $ (II) $, the only non-zero differentials are
	\begin{enumerate}[(i)]
		\item $ {}^{II}\dif_4(\langle \zeta_3\rangle ) = \langle s_1^2 - 3 s_2 \rangle , $
		\item $ {}^{II}\dif_6(\langle \zeta_5\rangle ) = \langle [2s_1^3 - 9s_1s_2 + 27s_3] \rangle , $
	\end{enumerate}
	and those induced from them via the Leibniz rule.
\end{lemma}

\begin{proof}
	Note that for a group $ G $, $ H^*(EG) = H^*(pt) $, since $ EG $ is weakly contractible.

	Consider the cohomological spectral sequence $ {}^{V}E_* $ of
	\begin{equation*}
		\PGL_3(\C) \to \EPGL_3(\C) \to \BPGL_3(\C).
	\end{equation*}
	Using similar results for $ \SL_3(\C) $, we find
	\begin{align*}
		{}^{V}E_2^{0q} & = H^q(\PGL_3(\C)) = \Lambda[\zeta_3, \zeta_5], \\
		{}^{V}E_2^{p0} & = H^p(\BPGL_3(\C)) = \Q[t_2, t_3].
	\end{align*}
	Hence we know $ {}^{V}E_2^{pq} = {}^{V}E_2^{p0} \otimes {}^{V}E_2^{0q} $, and $ {}^{V}E_2 $ is as in \autoref{table:VE2}.

	\begin{table}[!htbp]
		\centering
		\caption{The first few columns of $ {}^{V}E_2 $}
		\label{table:VE2}
		\renewcommand{\arraystretch}{1.3}
		\begin{tabular}{|r|C|C|C|C|C|C|C|C|C|C|}
			\hline
			8 & \zeta_3 \zeta_5 &   &   &   & \zeta_3 \zeta_5 t_2 &   & \zeta_3 \zeta_5 t_3 &   & \zeta_3 \zeta_5 t_2^2 & \ldots \\ \hline
			7 &                 &   &   &   &                     &   &                     &   &                       &        \\ \hline
			6 &                 &   &   &   &                     &   &                     &   &                       &        \\ \hline
			5 & \zeta_5         &   &   &   & \zeta_5t_2          &   & \zeta_5 t_3         &   & \zeta_5 t_2^2         & \ldots \\ \hline
			4 &                 &   &   &   &                     &   &                     &   &                       &        \\ \hline
			3 & \zeta_3         &   &   &   & \zeta_3t_2          &   & \zeta_3 t_3         &   & \zeta_3 t_2^2         & \ldots \\ \hline
			2 &                 &   &   &   &                     &   &                     &   &                       &        \\ \hline
			1 &                 &   &   &   &                     &   &                     &   &                       &        \\ \hline
			0 & 1               &   &   &   & t_2                 &   & t_3                 &   & t_2^2                 & \ldots \\ \hline
			& 0               & 1 & 2 & 3 & 4                   & 5 & 6                   & 7 & 8                     & \ldots \\ \hline
		\end{tabular}
	\end{table}

	As $ H^4(\EPGL_3(\C)) = 0 $, from convergence of $ {}^{V}E $ we obtain
	\begin{equation*}
		{}^{V}\dif_4(\langle \zeta_3\rangle ) = \langle t_2\rangle .
	\end{equation*}
	As $ H^6(\EPGL_3(\C)) = 0 $, similarly we get
	\begin{equation*}
		{}^{V}\dif_6(\langle \zeta_5\rangle ) = \langle t_3\rangle .
	\end{equation*}
	All other values of differentials can be deduced from this and the Leibniz rule.

	But as differentials commute with spectral sequence maps, the differential $ {}^{II}\dif_4 $ in the spectral sequence of $ (II) $ is
	\begin{equation*}
		{}^{II}\dif_4(\langle \zeta_3\rangle ) = \langle s_1^2 - 3 s_2\rangle .
	\end{equation*}
	Similarly,
	\begin{equation*}
		{}^{II}\dif_6(\langle \zeta_5\rangle ) = \langle [2s_1^3 - 9s_1s_2 + 27s_3]\rangle .
	\end{equation*}
\end{proof}

\begin{lemma}\label{lem:IIdif_props}
	The differentials in $ {}^{II}E_* $ are such that
	\begin{enumerate}[(1)]
		\item the page $ {}^{II}E_2 = {}^{II}E_3 = {}^{II}E_4 $ is as in \autoref{table:IIE_2_gens};
		\item the page $ {}^{II}E_5 = {}^{II}E_6 $ is as in \autoref{table:IIE_5_gens};
		\item the page $ {}^{II}E_7 = {}^{II}E_{\infty} $ is as in \autoref{table:IIE_inf_gens}.
	\end{enumerate}
\end{lemma}

\begin{proof}
	Recall that $ {}^{II}E_{2}^{pq} = H^p(\UU_{\hGL_3(\C)}) \otimes H^q(\PGL_3(\C)) $.
	Since there are no possible non-trivial differentials before $ \dif_4 $, the page $ {}^{II}E_2 = {}^{II}E_3 = {}^{II}E_4 $ is as in \autoref{table:IIE_2_gens}.

	Let us find the kernel $ \ker {}^{II}\dif_4^{4,3} \subset \zeta_3 \otimes H^4(\UU/\GL_3) $.
	Let $ p = a s_1^2 + b s_2 \in H^4(\UU/\GL_3) $ be a polynomial.
	Then
	\begin{equation*}
		{}^{II}\dif_4(\zeta_3 \otimes p) = \lambda (s_1^2 - 3 s_2) (a s_1^2 + b s_2) = \lambda s_1^4 \left( a + (b -3a) \frac{51}{25} - 3b \frac{369}{25} \right) = 0
	\end{equation*}
	if and only if $ b = -4a/33 $.
	Thus we see that the kernel is $ 1 $-dimensional, and we can take $ k_7 \coloneq \zeta_3 (33 s_1^2 - 4 s_2) $ as its generator.
	Using the Leibniz rule, we can now show that $ {}^{II}\dif_4^{4,8} $ is generated by $ k_{12} \coloneq \zeta_3 \zeta_5 (33 s_1^2 - 4 s_2) $.

	The image $ {}^{II}\dif_4(\zeta_3 \otimes s_1) = [s_1^3 - 3 s_1 s_2] $ is non-zero in $ H^6(\UU_{\hGL_3(\C)}) $, as $ s_1^3 - 3 s_1 s_2 $ is obviously linearly independent with the only relation $ 72s_1^3 - 39s_1s_2 + 7s_3 $ in $ H^6(\UU_{\hGL_3(\C)}) $.
	Using the Leibniz rule, we can conclude the same for $ {}^{II}\dif_4(\zeta_3 \zeta_5 \otimes s_1) $.

	From the above, we find that the page $ {}^{II}E_5 = {}^{II}E_6 $ is as in \autoref{table:IIE_5_gens}.

	The image $ {}^{II}\dif_6(\zeta_5) = [2s_1^3 - 9s_1s_2 + 27s_3] $ is non-zero in $ H^6(\UU_{\hGL_3(\C)}) / \im {}^{II}\dif_4 $.
	Indeed, it is straightforward to check (e.g. via a direct computation; see \cite[linear\_independence.sage]{github_calc}) that $ 2s_1^3 - 9s_1s_2 + 27s_3 $ is linearly independent with $ s_1^3 - 3 s_1 s_2 $ and $ 72s_1^3 - 39s_1s_2 + 7s_3 $ that define all the relations in $ H^6(\UU_{\hGL_3(\C)}) / \im({}^{II}\dif_4) $.

	Therefore, the page $ {}^{II}E_7 = {}^{II}E_{\infty} $ is as in \autoref{table:IIE_inf_gens}.
\end{proof}

\begin{table}[!htbp]
	\centering
	\caption{The page $ {}^{II}E_2 = {}^{II}E_3 = {}^{II}E_4 $ in terms of generators}
	\label{table:IIE_2_gens}
	\renewcommand{\arraystretch}{1.2}
	\begin{tabular}{|r|C|C|C|C|C|C|C|C|C|}
		\hline
		& 0           & 1 & 2               & 3 & 4                                  & 5 & 6                                       & 7 & 8                   \\
		\hline
		8 & \zeta_3 \zeta_5     &   & \zeta_3 \zeta_5 s_1     &   & \makecell{\zeta_3 \zeta_5 s_1^2\\ \zeta_3 \zeta_5 s_2}         &   & \makecell{\zeta_3\zeta_5[s_1^3]\\ \zeta_3\zeta_5[s_1s_2]}           &   & \zeta_3 \zeta_5 [s_2^2]     \\
		\hline
		7 &             &   &                 &   &                                    &   &                                         &   &                     \\
		\hline
		6 &     &   &    &   &         &   &          &   &     \\
		\hline
		5 & \zeta_5         &   & \zeta_5 s_1         &   & \makecell{\zeta_5 s_1^2\\ \zeta_5 s_2}                 &   & \makecell{\zeta_5[s_1^3]\\ \zeta_5[s_1s_2]}                 &   & \zeta_5 [s_2^2]         \\
		\hline
		4 &      &   &      &   &     &   &          &   &     \\
		\hline
		3 & \zeta_3         &   & \zeta_3 s_1         &   & \makecell{\zeta_3 s_1^2\\ \zeta_3 s_2}                 &   & \makecell{\zeta_3[s_1^3]\\ \zeta_3[s_1s_2]}                 &   & \zeta_3 [s_2^2]         \\
		\hline
		2 &             &   &                 &   &                                    &   &                                         &   &                     \\
		\hline
		1 &        &   &         &   &                  &   &                &   &          \\
		\hline
		0 & 1           &   & s_1             &   & \makecell{s_1^2\\ s_2}                         &   & \makecell{\left[s_1^3\right]\\ \left[s_1s_2\right]}                       &   & [s_2^2]             \\
		\hline
		& 0           & 1 & 2               & 3 & 4                                  & 5 & 6                                       & 7 & 8                   \\
		\hline
	\end{tabular}
\end{table}

\begin{table}[!htbp]
	\centering
	\caption{The page $ {}^{II}E_5 = {}^{II}E_6 $ in terms of generators}
	\label{table:IIE_5_gens}
	\renewcommand{\arraystretch}{1.2}
	\setlength{\tabcolsep}{4pt}
	\begin{tabular}{|r|C|C|C|C|C|C|C|C|C|}
		\hline
		& 0           & 1 & 2               & 3 & 4                                  & 5 & 6                                       & 7 & 8                   \\
		\hline
		8 &     &   &      &   & \zeta_3 \zeta_5 (33 s_1^2 - 4 s_2)         &   & \makecell{\zeta_3\zeta_5[s_1^3]\\ \zeta_3\zeta_5[s_1s_2]}           &   & \zeta_3 \zeta_5 [s_2^2]     \\
		\hline
		7 &             &   &                 &   &                                    &   &                                         &   &                     \\
		\hline
		6 &     &   &    &   &         &   &          &   &     \\
		\hline
		5 & \zeta_5         &   & \zeta_5 s_1         &   & \zeta_5 (s_1^2 \mod s_1^2 - 3 s_2)                     &   &  \zeta_5 ([s_1^3] \mod [s_1^3 - 3 s_1 s_2])                  &   &       \\
		\hline
		4 &      &   &      &   &     &   &          &   &     \\
		\hline
		3 &          &   &          &   & \zeta_3 (33 s_1^2 - 4 s_2)                 &   & \makecell{\zeta_3[s_1^3]\\ \zeta_3[s_1s_2]}                 &   & \zeta_3 [s_2^2]         \\
		\hline
		2 &             &   &                 &   &                                    &   &                                         &   &                     \\
		\hline
		1 &        &   &         &   &                  &   &                &   &          \\
		\hline
		0 & 1           &   & s_1             &   & s_1^2 \mod s_1^2 - 3 s_2                        &   & [s_1^3] \mod [s_1^3 - 3 s_1 s_2]                   &   &   \\
		\hline
		& 0           & 1 & 2               & 3 & 4                                  & 5 & 6                                       & 7 & 8                   \\
		\hline
	\end{tabular}
\end{table}

\begin{table}[!htbp]
	\centering
	\caption{The page $ {}^{II}E_7 = {}^{II}E_{\infty} $ in terms of generators}
	\label{table:IIE_inf_gens}
	\renewcommand{\arraystretch}{1.2}
	\setlength{\tabcolsep}{4pt}
	\begin{tabular}{|r|C|C|C|C|C|C|C|C|C|}
		\hline
		& 0           & 1 & 2               & 3 & 4                                  & 5 & 6                                       & 7 & 8                   \\
		\hline
		8 &     &   &      &   & \zeta_3 \zeta_5 (33 s_1^2 - 4 s_2)         &   & \makecell{\zeta_3\zeta_5[s_1^3]\\ \zeta_3\zeta_5[s_1s_2]}  &   & \zeta_3 \zeta_5 [s_2^2]     \\
		\hline
		7 &             &   &                 &   &                                    &   &                                         &   &                     \\
		\hline
		6 &     &   &    &   &         &   &          &   &     \\
		\hline
		5 &     &   & \zeta_5 s_1         &   & \zeta_5 (s_1^2 \mod s_1^2 - 3 s_2)    &   & \zeta_5 ([s_1^3] \mod [s_1^3 - 3 s_1 s_2])                  &   &       \\
		\hline
		4 &      &   &      &   &     &   &          &   &     \\
		\hline
		3 &          &   &          &   & \zeta_3 (33 s_1^2 - 4 s_2)           &   & \makecell{\zeta_3[s_1^3]\\ \zeta_3[s_1s_2]}                 &   & \zeta_3 [s_2^2]         \\
		\hline
		2 &             &   &                 &   &                                    &   &                                         &   &                     \\
		\hline
		1 &        &   &         &   &                  &   &                &   &          \\
		\hline
		0 & 1           &   & s_1             &   & s_1^2 \mod s_1^2 - 3 s_2                        &   &                   &   &   \\
		\hline
		& 0           & 1 & 2               & 3 & 4                                  & 5 & 6                                       & 7 & 8                   \\
		\hline
	\end{tabular}
\end{table}

The mixed Hodge structure weights on $ H^*(\PGL_3(\C)) $ and $ H^*(\UU_{\hGL_3(\C)}) $ extend to the spectral sequence, yielding
\begin{theorem}\label{thm:cohom_sp_curves}
	As a graded vector space, together with its mixed Hodge structure, $ H^*(\UU / \C^{\times}) $ is given by the table below.
	\begin{equation*}
		\resizebox{\textwidth}{!}{$
			\begin{array}{c|ccccccccc}
				n                    & 0     & 2      & 4      & 7                 & 9                 & 11                & 12     & 14                & 16     \\ \hline
				H^n(\UU / \C^{\times}) & \Q(0) & \Q(-1) & \Q(-2) & \Q(-4)^{\oplus 2} & \Q(-5)^{\oplus 3} & \Q(-6)^{\oplus 2} & \Q(-7) & \Q(-8)^{\oplus 2} & \Q(-9)
			\end{array}
		$}
	\end{equation*}
\end{theorem}

\subsection{Multiplicative structure of \texorpdfstring{$ H^{*}(\UU / \C^{\times};\Q) $}{}}\label{sec:curves_multiplication}

We use the multiplicative structure on $ {}^{II} E_{\infty} $ to determine the multiplication in $ H^*( \UU / \C^{\times} ) $.
For brevity, write $ H^k \coloneq H^k(\UU/ \C^{\times}; \Q) $.

\begin{table}[!htbp]
	\centering
	\caption{Notation for generators of $ H^*(\UU / \C^{\times}) $}
	\label{table:cohom_UoverC_gens}
	\renewcommand{\arraystretch}{1.4}
	\begin{tabular}{|c|c|}
		\hline
		Symbol   & Definition                                                                             \\
		\hline
		$a$      & $ s_1 \in {}^{II}E^{2,1}_{\infty} = H^{2} $                                            \\
		\hline
		$k_{7}$  & $ \zeta_3 (33 s_1^2 - 4 s_2) \in {}^{II}E^{4,3}_{\infty} \subset H^{7} $               \\
		\hline
		$k'$     & element of $ H^{7} $ corresponding to $ \zeta_5 s_1 \in {}^{II}E^{2,5}_{\infty} $      \\
		\hline
		$l_{9}$  & $ \zeta_3([-9 s_1 s_2 + 17 s_3]) \in {}^{II}E^{6,3}_{\infty} \subset H^{9} $           \\
		\hline
		$k_{12}$ & $ \zeta_3 \zeta_5 (33 s_1^2 - 4 s_2) \in {}^{II}E^{4,8}_{\infty} =  H^{12} $           \\
		\hline
		$l_{14}$ & $ \zeta_3 \zeta_5 ([-9 s_1 s_2 + 17 s_3]) \in {}^{II}E^{6,8}_{\infty} \subset H^{14} $ \\
		\hline
	\end{tabular}
\end{table}

\begin{theorem}\label{thm:curves_mult}
	The ring $ H^*(\UU / \C^{\times}) $ is generated by the elements described in \autoref{table:cohom_UoverC_gens}, with multiplication given by \autoref{table:cohom_UoverC_mult_table}.
	Every product of two basis elements that is left blank there is zero.

	\begin{table}[!htbp]
		\centering
		\caption{Multiplication table of $ H^*(\UU / \C^{\times}) $}
		\label{table:cohom_UoverC_mult_table}
		\renewcommand{\arraystretch}{1.35}
		\setlength{\tabcolsep}{2pt}
		\begin{tabular}{CC|CCCCCCCCCCCCC}
			&           & 2         & 4         & 7        & 7       & 9   & 9      & 9     & 11     & 11 & 12        & 14        & 14 & 16 \\
			&           & a         & a^2       & k_7      & k'      & l_9 & ak_7   & ak'   & a^2k_7 & a^2k' & k_{12}    & ak_{12}   & l_{14} & a^2k_{12} \\
			\hline
			2  & a         & a^2       &           & ak_7     & ak'     &     & a^2k_7 & a^2k' &        &    & ak_{12}   & a^2k_{12} &    &    \\
			4  & a^2       &           &           & a^2k_7   & a^2k'   &     &        &       &        &    & a^2k_{12} &           &    &    \\
			7  & k_7       & ak_7      & a^2k_7    &            & ak_{12}   &     &            & a^2k_{12} &        &    &           &           &    &    \\
			7  & k'        & ak'       & a^2k'     & -ak_{12}   &           &     & -a^2k_{12} &           &        &    &           &           &    &    \\
			9  & l_9       &           &           &            &           &     &            &           &        &    &           &           &    &    \\
			9  & ak_7      & a^2k_7    &           &            & a^2k_{12} &     &            &           &        &    &           &           &    &    \\
			9  & ak'       & a^2k'     &           & -a^2k_{12} &           &     &            &           &        &    &           &           &    &    \\
			11 & a^2k_7    &           &           &          &         &     &        &       &        &    &           &           &    &    \\
			11 & a^2k'     &           &           &          &         &     &        &       &        &    &           &           &    &    \\
			12 & k_{12}    & ak_{12}   & a^2k_{12} &          &         &     &        &       &        &    &           &           &    &    \\
			14 & ak_{12}   & a^2k_{12} &           &          &         &     &        &       &        &    &           &           &    &    \\
			14 & l_{14}    &           &           &          &         &     &        &       &        &    &           &           &    &    \\
			16 & a^2k_{12} &           &           &          &         &     &        &       &        &    &           &           &    &
		\end{tabular}
	\end{table}
\end{theorem}

\begin{proof}

	For the product $ H^i \smile H^{j} \to H^{i+j} $, all three groups are non-zero only for the following pairs of degrees $ \{i, j\} $:
	\begin{equation*}
		\{2,2\}, \{2,7\}, \{2,9\}, \{2,12\}, \{2,14\}, \{4,7\}, \{4,12\}, \{7,7\}, \{7,9\} .
	\end{equation*}
	{\boldmath $ H^2 \smile H^{2\ } \to H^{4} $:} Obviously, $ a^2 = s_1^2 \mod s_1^2 - 3 s_2 \neq 0 $, and we can take it as the generator of $ H^4 = \langle  a^2 \rangle $.

	{\boldmath $ H^2 \smile H^{7\ } \to H^{9} $:} Here, we use the same arguments as in the case $ \{5, 7\} $ in \cite[Theorem~B]{Dol2}.
	The elements $ k_7 $ and $ k' $ are linearly independent, as $  k_7 \in {}^{II}E_{\infty}^{4,3} = F^{4}H^{7} = F^{3}H^{7} $, and $ k' $ corresponds to $ \zeta_5 s_1 \in {}^{II}E_{\infty}^{2,5} = F^{2}H^{7} / F^{3}H^{7} $, that is, they lie in different filtration degrees.
	Therefore, we can take them as the generators of $ H^7 = \langle k_7, k' \rangle $.
	\begin{enumerate}[(1), leftmargin=*]
		\item One verifies that the product $ a k_7 = \zeta_3 ([33 s_1^3 - 4 s_1s_2]) \neq 0 $ is non-zero (as $ [33 s_1^3 - 4 s_1s_2] $ is non-zero in $ H^6(\UU_{\hGL_3(\C)}; \Q) $ -- direct computation \cite[linear\_independence.sage]{github_calc} as earlier can be used to verify).

		\item The product $ {}^{II}E_{\infty}^{2,0} \times {}^{II}E_{\infty}^{2,5} \to {}^{II}E_{\infty}^{4,5} $ takes $ s_1 $ and $ \zeta_5 s_1 $ to $ \zeta_5 (s_1^2 \mod s_1^2 - 3 s_2) \neq 0 $.
		Thus it is non-zero on the level of filtrations, and therefore also non-zero in cohomology, i.e. $ a k' \neq 0 $ in $ H^9 $.
	\end{enumerate}
	{\boldmath $ H^2 \smile H^{9\ } \to H^{11} $:} The element $ l_{9} = \zeta_3 [-9 s_1 s_2 + 17 s_3] $ is non-zero in $ {}^{II}E^{6,3}_{\infty} $, as $ -9 s_1 s_2 + 17 s_3 $ is obviously linearly independent with the only relation $ 72s_1^3 - 39s_1s_2 + 7s_3 $ in $ H^6(\UU_{\hGL_3(\C)}) $.

	The elements $ ak_7, ak' $ and $ l_9 $ are linearly independent.
	Indeed, $ l_9 = \zeta_3([-9 s_1 s_2 + 17 s_3]) $ and $ ak_7 = \zeta_3 ([33 s_1^3 - 4 s_1s_2]) $ are obviously independent, and $ ak' $ is linearly independent with both of them for the same reasons as for $ k_7 $ and $ k' $.
	Therefore, they can be taken as the generators of $ H^{9} = \langle ak_7, ak', l_9 \rangle $.

	It can be checked (\cite[linear\_independence.sage]{github_calc}), that \mbox{$ [s_1( -9 s_1 s_2 + 17 s_3)] $} is zero in $ H^8(\UU_{\hGL_3(\C)}) $.
	Consequently, $ a l_9 = 0 $.

	Now, the same argument as in the case of $ \{2,7\} $ shows that $ a^2 k_7 \neq 0 \neq a^2 k' $.
	Moreover, they are linearly independent for the same reasons, and therefore generate $ H^{11} = \langle a^2 k_7, a^2 k' \rangle $.

	{\boldmath $ H^2 \smile H^{12} \to H^{14} $:} Since the row $ {}^{II}E^{*,8}_{\infty} $ is obtained from $ {}^{II}E^{*,3}_{\infty} $ by multiplication by $ \zeta_5 $, the same argument as in the case of $ \{2,7\} $, with $ k_{12} $ substituted for $ k_7 $, shows that $ a k_{12} \neq 0 $ in $ H^{14} $.
	Again, $ l_{14} = \zeta_3 \zeta_5 [-9 s_1 s_2 + 17 s_3] $ is non-zero, and $ a k_{12} $ and $ l_{14} $ are obviously linearly independent.
	Therefore, $ H^{14} = \langle a k_{12}, l_{14} \rangle $.

	{\boldmath $ H^2 \smile H^{14} \to H^{16} $:} By an argument analogous to that for $ \{2,9\} $, one can see that $ a l_{14} = 0 $ and $ a^2k_{12} \neq 0 $.
	Consequently, $ H^{16} = \langle a^2k_{12} \rangle $.

	{\boldmath $ H^4 \smile H^{7\ } \to H^{11} $:} By associativity of multiplication, this is equivalent to $ \{2,9\} $.

	{\boldmath $ H^4 \smile H^{12} \to H^{16} $:} By associativity of multiplication, this is equivalent to $ \{2,14\} $.

	{\boldmath $ H^7 \smile H^{7\ } \to H^{14} $:} Since $ k_7 \cdot k_7 = - k_7 \cdot k_7 $ (as $ k_7 $ has odd degree), and similarly for $ k' $, these squares vanish, so the only potentially non-zero product is $ k_7 k' $.
	On the level of $ {}^{II}E_{\infty} $, it is $ k_7 \cdot \zeta_5 s_1 =  \zeta_3 \zeta_5 ([33 s_1^3 - 4 s_1 s_2]) $, which we know is non-zero.
	By the same argument as in the case of $ \{2,7\} $, it is non-zero on the level of cohomology.
	Moreover, by the previous choice of representatives, we know that this product corresponds to $ a k_{12} $.
	Thus $ k_7 k' = a k_{12} = - k' k_7 $.

	{\boldmath $ H^7 \smile H^{9\ } \to H^{16} $:} There are three potentially non-zero products, up to a permutation of factors: $ k_7 l_9, k' l_9$, and $ a k_7 k' $.

	Since $ a^2 k_{12} $ is a generator of $ H^{16} $, by $ \{7,7\} $, the product $ a k_7 k' = a^2 k_{12} $ is non-zero.

	For $ k_7 \in {}^{II}E^{4,3}_{\infty} \subset H^{7} $ and $ l_9 \in {}^{II}E^{6,3}_{\infty} \subset H^{9} $, their product $ k_7 l_9 = -l_9 k_7 $ lies in the trivial group \mbox{$ {}^{II}E^{10,6}_{\infty} = F^{10}H^{16} = 0 $}, and therefore must be zero.

	Recall that on the level of $ {}^{II}E_{\infty} $, class $ k' $ corresponds to $ \zeta_5 s_1 $, and that $ l_9 = \zeta_3([-9 s_1 s_2 + 17 s_3]) $.
	The product $ l_9 \cdot \zeta_5 s_1 = \zeta_3 \zeta_5 ([-9 s_1^2 s_2 + 17 s_1 s_3]) = 0 $, as $ [-9 s_1^2 s_2 + 17 s_1 s_3] = 0 $ in $ H^8(\UU_{\hGL_3(\C)}) $.
	It follows that the product also vanishes in cohomology, since the product of representatives can be taken as a representative of the product.
	Thus $  k' l_9 = -l_9 k' = 0 $.

	All relations are determined by graded-commutativity and the products listed above.
\end{proof}

\section{Related maps of cohomology rings}
\label{sec:maps}

The aim of this section is to compute explicitly the ring morphisms in the following diagram:
\begin{equation*}
	\begin{tikzcd}
		H^*(\UU^{st}) \arrow[d] & H^*(\UU^{st}/\C^{\times}) \arrow[l] \arrow[d] & H^*(M^{st}) \arrow[l] \arrow[d] \\
		H^*(\UU^{nod})          & H^*(\UU^{nod}/\C^{\times}) \arrow[l]          & H^*(M^{nod}) \arrow[l]
	\end{tikzcd}
\end{equation*}
This diagram is induced by the following commutative diagram:
\begin{equation*}
	\begin{tikzcd}
		\UU^{st} \arrow[r]            & \UU^{st}/\C^{\times} \arrow[r]            & M^{st}            \\
		\UU^{nod} \arrow[r, "p"] \arrow[u] & \UU^{nod}/\C^{\times} \arrow[r, "q"] \arrow[u] & M^{nod} \arrow[u]
	\end{tikzcd}
\end{equation*}
Here, $ \UU^{st} \subset \Pi $ and $ \UU^{nod} \subset \Pi $ are the sets of equations defining, respectively, GIT-stable and nodal quartics in the complex projective plane, and
\begin{gather*}
M^{st} = \UU^{st}/\GL_3(\C) = (\UU^{st}/\C^{\times})/\PGL_3(\C) , \\
M^{nod} = \UU^{nod}/\GL_3(\C) = (\UU^{nod}/\C^{\times})/\PGL_3(\C)
\end{gather*}
are the corresponding moduli spaces.
The vertical maps are inclusions, and the horizontal maps are quotient maps.

Our goal is to determine these maps explicitly.

\subsection{Notation and previous results}\label{sec:maps_previous_results}

The following results will be used throughout this section.

\begin{theorem}\label{thm:bgk_results}
	In the nodal case, the following assertions hold.
	\begin{itemize}
		\item For the moduli space $ M^{nod} $, we have $ H^*(M^{nod}) = \Q[a] / a^4 $, where $ a \in H^2(M^{nod}) $ is of degree $ 2 $.

		\item For the space of equations $ \UU^{nod} $, $ H^*(\UU^{nod}) = \Lambda[z_3, z'_5, z'_7] $, where $ z_i $ and $ z'_i $ are of degree $ i $.

		\item The natural map $ H^*(\UU^{nod}) \to H^*(\GL_3(\C)) $ sends $ z_3 \mapsto \xi_3$, $z'_5 \mapsto \xi_5$, and $z'_7 \mapsto 0 $.

		\item For the space of nodal curves $ \UU^{nod}/ \C^{\times} $, $ H^*(\UU^{nod}/ \C^{\times}) = \Lambda[z_5, z_7] \otimes \Q[a'] / (a'^2) $, where $ a' = q^*(a)$, $ z_i' = p^*(z_i) $, and $ p^*(a')=0 $.
	\end{itemize}
\end{theorem}

\begin{proof}
	See Lemmas 29--31 in \cite[Section 4]{BerGorKon23}.
\end{proof}

Next, we use the equivariant Euler class of a vector bundle $ \overline{E} $, from which the relations of the ring $ H^*(M^{st}) $ are obtained in \cite{Dol2}.
In the proof of \autoref{thm:key_map} it is compared with its analogue for nodal quartics.
Its definition needs the following notation.

Let $ G \coloneq \GL_3(\C) $, and let $ T \subset G $ be the subgroup of diagonal matrices.
The cohomology rings of their classifying spaces are
\begin{equation*}
	H^*(BT) = \Q[\varepsilon_0,\varepsilon_1,\varepsilon_2] , \qquad H^*(BG) = \Q[s_1,s_2,s_3] ,
\end{equation*}
where $ s_i $ is the $ i $-th elementary symmetric polynomial in $ \varepsilon_0 $, $ \varepsilon_1 $, $ \varepsilon_2 $.
The integration along the fibre of the fibre bundle $ G/T \to BT \to BG $ \cite[Section~3]{Dol2} is denoted by
\begin{equation*}
	\int \colon H^*(BT) \to H^{*-6}(BG) .
\end{equation*}

Let
\begin{equation*}
	P \coloneq \left\{ (p,l) \in \C P^2 \times \C P^{2\vee} \mid p \in l \right\}
\end{equation*}
be the incidence variety of points of $ \C P^2 $ and lines through them.
For $ F \in \Pi $, let $ \Sing(F) \subset P $ be the set of pairs $ (p,l) $ such that either $ p $ is a triple point of the quartic $ \V(F) $ and $ l $ is a $4$-fold tangent to it at $ p $, or $ p $ is a tacnode of $ \V(F) $ and $ l $ is its $3$-fold tangent, as defined in \autoref{sec:intro}.
The pairs $ (F,x) $ with $ x \in \Sing(F) $ form a subbundle $ E $ of the trivial vector bundle $ \Pi \times P $ over $ P $, and $ \overline{E} $ is the quotient bundle:
\begin{equation*}
	E \coloneq \left\{ (F,x) \in \Pi \times P \mid x \in \Sing(F) \right\} , \qquad \overline{E} \coloneq (\Pi \times P) / E .
\end{equation*}

\begin{theorem}[{\cite[Theorem~3.10]{Dol2}}]\label{thm:stable_euler_class}
	The equivariant Euler class of $ \overline{E} $ is
	\begin{equation*}
		e_G = \prod \dif \chi_i = 4\varepsilon_0(3\varepsilon_0 +\varepsilon_1)(3\varepsilon_0 +\varepsilon_2)(2\varepsilon_0 +2\varepsilon_1)(\varepsilon_0 + 3\varepsilon_1)(2\varepsilon_0 + \varepsilon_1 + \varepsilon_2) .
	\end{equation*}
\end{theorem}

Finally, we use the cohomology ring of the space of equations $ \UU = \UU^{st} $, which is computed in \cite{Dol1} and \cite{Dol2}.
\begin{theorem}[{\cite[Theorem~A]{Dol1}}]\label{thm:cohom_of_equations}
	As a graded vector space, together with its mixed Hodge structure, the singular cohomology $ H^*(\UU) $ of the space $ \UU $ of equations of GIT-stable quartics is given by the table below.
	\begin{equation*}
		\resizebox{0.95\textwidth}{!}{$
			\begin{array}{c|ccccccccc}
				n      & 0     & 5      & 7                 & 9      & 10     & 12                & 14     & 15     & 17      \\ \hline
				H^n(\UU) & \Q(0) & \Q(-3) & \Q(-4)^{\oplus 2} & \Q(-5) & \Q(-6) & \Q(-7)^{\oplus 3} & \Q(-8) & \Q(-9) & \Q(-10)
			\end{array}
		$}
	\end{equation*}
\end{theorem}

The ring structure of $ H^*(\UU) $ is stated in terms of a spectral sequence.
Let $ {}^{G}E_* $ be the cohomological spectral sequence of
\begin{equation*}
	G \to \UU \to \UU / G .
\end{equation*}
By \cite[Corollary A.1]{BerGorKon23}, its second page is
\begin{equation*}
	{}^{G}E_2^{p,q} = H^q(G) \otimes H^p(\UU / G) .
\end{equation*}
Here $ H^*(G) = \Lambda[\xi_1, \xi_3, \xi_5] $, where $ \xi_i $ has degree $ i $.
The ring $ H^*(\UU / G) = H^*(M^{st}) $ is the quotient of $ \Q[s_1,s_2,s_3] $ described in \autoref{thm:cohom_ring_moduli}, and $ [f(s_1,s_2,s_3)] $ denotes the class of a polynomial $ f(s_1,s_2,s_3) $ in this quotient.
For $ a \in H^*(G) $ and $ b \in H^*(\UU / G) $, we write $ ab \coloneq a \otimes b $.

\begin{theorem}[{\cite[Theorem~4.1]{Dol2}}]
	The page $ {}^{G}E^{}_{\infty} $ is as in \autoref{table:GE_inf_gens}.

	\begin{table}[!htbp]
		\centering
		\caption{The page ${}^{G}E^{}_{\infty}$ in terms of generators}
		\label{table:GE_inf_gens}
		\renewcommand{\arraystretch}{1.3}
		\begin{tabular}{|r|C|C|C|C|C|C|C|C|C|}
			\hline
			& 0     & 1 & 2 & 3 & 4                            & 5 & 6                                         & 7 & 8                         \\
			\hline
			9 &       &   &   &   &                              &   & \xi_1 \xi_3 \xi_5 [51 s_1^3 - 25 s_1 s_2] &   & \xi_1 \xi_3 \xi_5 [s_2^2] \\
			\hline
			8 &       &   &   &   & \xi_3 \xi_5 (s_2 \mod s_1^2) &   &                                           &   &                           \\
			\hline
			7 &       &   &   &   &                              &   &                                           &   &                           \\
			\hline
			6 &       &   &   &   &                              &   & \xi_1 \xi_5 [51 s_1^3 - 25 s_1 s_2]       &   & \xi_1 \xi_5 [s_2^2]       \\
			\hline
			5 & \xi_5 &   &   &   &                              &   &                                           &   &                           \\
			\hline
			4 &       &   &   &   &                              &   & \xi_1 \xi_3 [51 s_1^3 - 25 s_1 s_2]       &   & \xi_1 \xi_3 [s_2^2]       \\
			\hline
			3 &       &   &   &   & \xi_3 (s_2 \mod s_1^2)       &   &                                           &   &                           \\
			\hline
			2 &       &   &   &   &                              &   &                                           &   &                           \\
			\hline
			1 &       &   &   &   &                              &   & \xi_1 [51 s_1^3 - 25 s_1 s_2]             &   & \xi_1 [s_2^2]             \\
			\hline
			0 & 1     &   &   &   &                              &   &                                           &   &                           \\
			\hline
			& 0     & 1 & 2 & 3 & 4                            & 5 & 6                                         & 7 & 8                         \\
			\hline
		\end{tabular}
	\end{table}

\end{theorem}

The generators of $ H^*(\UU) $ that we use are those of \cite[Table~9]{Dol2}, listed in \autoref{table:cohom_U_gens}.
The class $ e $, which \cite[Remark~4.1]{Dol2} leaves free, is fixed by the last row of the table.
For brevity, we denote $ H^k(\UU; \Q) $ by $ H^k $.
\begin{table}[!htbp]
	\centering
	\caption{Definitions of some useful elements in $ H^*(\UU) $}
	\label{table:cohom_U_gens}
	\renewcommand{\arraystretch}{1.3}
	\begin{tabular}{|c|c|}
		\hline
		Symbol & Definition                                                                                     \\
		\hline
		$x$    & $ \xi_5 \in {}^{G}E^{0,5}_{\infty} = H^{5} $                                                  \\
		\hline
		$y$    & $ \xi_1 [51 s_1^3 - 25 s_1 s_2] \in {}^{G}E^{6,1}_{\infty} \subset H^{7} $                     \\
		\hline
		$y'$   & element of $ H^{7} $ corresponding to $ \xi_3 (s_2 \mod s_1^2) \in {}^{G}E^{4,3}_{\infty} $    \\
		\hline
		$z$    & $ \xi_1 [s_2^2] \in {}^{G}E^{8,1}_{\infty} = H^{9} $                                           \\
		\hline
		$t$    & $ \xi_1 \xi_3 [51 s_1^3 - 25 s_1 s_2] \in {}^{G}E^{6,4}_{\infty} = H^{10} $                    \\
		\hline
		$e$    & the image of $ k_{12} $ in $ H^{12} $ under \autoref{thm:maps_curve_to_equations}                \\
		\hline
	\end{tabular}
\end{table}

\begin{theorem}[{\cite[Theorem~B]{Dol2}}]\label{thm:eqs_mult}
	As a ring, $ H^*(\UU) $ is generated by classes
	\begin{equation*}
		x \in H^5, \quad y, y' \in H^7, \quad z \in H^9, \quad t \in H^{10}, \quad e \in H^{12} ,
	\end{equation*}
	with the only non-trivial products given by:
	\begin{equation*}
		xy = -yx, \quad xy'=-y'x , \quad xz=-zx , \quad xt=tx , \quad xe=ex .
	\end{equation*}
	Moreover, $ e, xy , xy' \in H^{12} $ are linearly independent.
\end{theorem}

\subsection{Maps induced by several natural morphisms of spaces}

The map {\boldmath $ H^*(M^{st}) \to H^*(M^{nod}) $} determines the other two vertical maps in the diagram above.

\begin{theorem}\label{thm:key_map}
	The ring $ H^*(M^{nod}) $ is a quotient of $ H^*(M^{st}) $, and \mbox{$ f \colon H^*(M^{st}) \to H^*(M^{nod}) $} is the corresponding quotient map.
	Since it is a morphism of graded cohomology rings, it induces for each $ H^{2k} $ a quotient of $\Q$-vector spaces, described in the table below.
	\begin{equation*}
		{
			\begin{array}{|c|c|c|c|c|c|c|c|}
				\hline
				n            & 2   & 4     & 4    & 6       & 6         & 6                & 8                    \\
				\hline
				H^n(M^{st})  & s_1 & s_1^2 & s_2  & [s_1^3] & [s_1 s_2] & [s_3]            & \phi \in H^8 \\
				\hline
				H^n(M^{nod}) & a   & a^2   & 3a^2 & a^3     & 3a^3      & \frac{45}{7} a^3 & 0                    \\
				\hline
			\end{array}
		}
	\end{equation*}
	In the table, $[P(s_1, s_2, s_3)]$ denotes the class of the polynomial $P(s_1, s_2, s_3)$ modulo the relations in $ H^*(M^{st}) $.
	Each element in the top row maps to the corresponding element in the bottom row.
	Repeated degrees correspond to distinct generators in the same cohomological degree.
\end{theorem}

\begin{proof}
	Consider the diagram
	\begin{equation*}
		\begin{tikzcd}
			& H^*(M^{st}) \arrow[dd, "f", dashed] \\
			H^*(\BGL_3(\C)) \arrow[rd, "g", two heads] \arrow[ru, "h", two heads] &                                     \\
			& H^*(M^{nod})
		\end{tikzcd}
	\end{equation*}
	where both diagonal maps are quotient maps.
	If the map $ g $ satisfies the universal property condition of the quotient map $ h $, then there is a unique map $ f \colon H^*(M^{st}) \to H^*(M^{nod}) $ that makes the diagram commutative -- the quotient map.

	Thus, it suffices to verify the condition of the universal property.
	Since both cohomology rings $ H^*(M^{st}) $ and $ H^*(M^{nod}) $ are generated by the same elements, it suffices to check that the set of relations on them in $ H^*(M^{nod}) $ includes the set of relations in $ H^*(M^{st}) $.

	Let $ e^{st} $ and $ e^{nod} $ be the equivariant Euler classes defined as earlier (see \autoref{thm:stable_euler_class}).
	Then
	\begin{align*}
		e^{st}  & = 8 \varepsilon_0 (3 \varepsilon_0+\varepsilon_1) (3 \varepsilon_0+\varepsilon_2) (\varepsilon_0+\varepsilon_1) (2 \varepsilon_0+\varepsilon_1+\varepsilon_2) (\varepsilon_0+3 \varepsilon_1), \\
		e^{nod} & = -8 \varepsilon_0 (3 \varepsilon_0+\varepsilon_1) (3 \varepsilon_0+\varepsilon_2) (\varepsilon_0+\varepsilon_1) (2 \varepsilon_0+\varepsilon_1+\varepsilon_2).
	\end{align*}
	We already calculated $ e^{st} $ in \autoref{thm:stable_euler_class}.
	We can calculate $ e^{nod} $ similarly.
	The key observation is that a polynomial $ F $ with $ (p,l) \in \Sing(F) $ is a polynomial of a quartic with node in $ (p,l) $, together with an additional constraint -- Condition~(4) of \cite[Theorem~3.1]{Dol1}, by which the cubic part of the Taylor expansion of the equation at $ p $ vanishes on $ l $.
	In notation of the proof of \cite[Theorem~3.10]{Dol2} it means precisely that the monomial $ xy^3 $ that gives the factor $ -(\varepsilon_0+3 \varepsilon_1) $ does not survive in the nodal case.
	Hence
	\begin{equation*}
		\int e^{st} = -8(72s_1^3 - 39s_1s_2 + 7s_3),\quad
		\int e^{nod} = 48 (3s_1^2 - s_2).
	\end{equation*}
	A direct computation shows that
	\begin{align*}
		\int \varepsilon_0 e^{nod} & = 8 (18s_1^3 - 21s_1s_2 +7s_3), \\
		\int \varepsilon_1 e^{nod} & = s_1 \int e^{nod},              \\
		\int \varepsilon_2 e^{nod} & = - \int \varepsilon_0 e^{nod} .
	\end{align*}
	Moreover
	\begin{align*}
		\int e^{st} = - \int \varepsilon_0 e^{nod} - 3 s_1 \int e^{nod}.
	\end{align*}
	Thus, by the universal property, the map $ f \colon H^*(M^{st}) \to H^*(M^{nod})$ is the quotient map.
	It remains to compute explicitly the images of generators in $ H^*(M^{st}) $.

	Using the relations above, we see that the cohomology ring $ H^*(M^{nod}) $ is non-zero only in the following degrees:
	\begin{align*}
		H^0(M^{nod}) & = \langle 1 \rangle                                                                                                                    \\
		H^2(M^{nod}) & = \langle  s_1 \rangle                                                                                                                 \\
		H^4(M^{nod}) & = \langle s_1^2,\ s_2\ \mid\ \int e^{nod} \rangle  =                                                                                   \\
		& = \langle s_1^2,\ s_2\ \mid\ 3 s_1^2 - s_2 \rangle                                                                                     \\
		H^6(M^{nod}) & = \langle  s_1^3,\ s_1s_2,\ s_3\ \mid\ \int \varepsilon_0 e^{nod},\ \int \varepsilon_1 e^{nod},\ \int \varepsilon_2 e^{nod} \rangle  = \\
		& = \langle  s_1^3,\ s_1s_2,\ s_3\ \mid\ s_1s_2 - 3s_1^3 ,\ s_3 - \frac{45}{7}s_1^3 \rangle
	\end{align*}
	Recall that we computed $ H^*(M^{st}) $ explicitly in \autoref{thm:cohom_ring_moduli}.
	From this, the images of the generators in $ H^*(M^{st}) $ can be computed directly by taking them modulo new relations in $ H^*(M^{nod}) $.
\end{proof}

Consider the map {\boldmath $ H^*(M^{st}) \to H^*(\UU^{st} / \C^{\times}) $}.

\begin{theorem}\label{thm:map_moduli_curves}
	Under the natural map $ H^*(M^{st}) \to H^*(\UU^{st} / \C^{\times}) $, the generators $ s_1 $ and $ s_2 $ of the ring $ H^*(M^{st}) $ map as in the following table.
	\begin{equation*}
		{
			\begin{array}{|c|c|c|}
				\hline
				n                                      & 2   & 4               \\
				\hline
				H^n(M^{st})      & s_1 & s_2             \\
				\hline
				H^n(\UU^{st}/\C^{\times})  & a   & \frac{1}{3} a^2 \\
				\hline
			\end{array}
		}
	\end{equation*}
\end{theorem}

\begin{proof}
	From \autoref{lem:cohom_base_vs_totsp} and \autoref{table:IIE_inf_gens} we immediately deduce that the generator $ s_1 \in H^*(M^{st}) $ maps to \mbox{$ s_1 = a \in H^*(\UU^{st}/\C^{\times}) $}.
	Similarly, we find that the generator $ s_2 \in  H^*(M^{st}) $ maps to \mbox{$ (s_2 \mod s_1^2 - 3 s_2) = \frac{1}{3} (s_1^2 \mod s_1^2 - 3 s_2) = \frac{1}{3} a^2 \in H^*(\UU^{st}/\C^{\times}) $}.
\end{proof}

We now determine the map {\boldmath $ H^*(\UU^{st} / \C^{\times}) \to H^*(\UU^{nod} / \C^{\times}) $}.
Let $ {}^{st}E_r $ denote the Leray spectral sequence associated with the quotient map
\begin{equation*}
	\UU^{st} / \C^{\times} \longrightarrow (\UU^{st} / \C^{\times}) / \PGL_3(\C) = M^{st} ,
\end{equation*}
and similarly for $ {}^{nod}E_r^{} $.
By \cite[Corollary A.1]{BerGorKon23}, we have
\begin{align*}
	{}^{st}E_2^{}  & = H^*(\PGL_3(\C)) \otimes H^*(M^{st}),   \\
	{}^{nod}E_2^{} & = H^*(\PGL_3(\C)) \otimes H^*(M^{nod}) .
\end{align*}
The morphism of the underlying spaces induces, by functoriality, a morphism of Leray spectral sequences $ {}^{st}E_r \to {}^{nod}E_r $, which can be computed using the map in \autoref{thm:key_map}.
The induced morphism of spectral sequences yields the ring morphism \mbox{$ H^*(\UU^{st}/ \C^{\times}) \to H^*(\UU^{nod}/ \C^{\times}) $} in question.

We determine this map explicitly in terms of multiplicative generators.
As these generators are not uniquely determined, we fix in the proof a choice compatible with the multiplicative structure.

\begin{remark}\label{rmk:pinned_generators}
	The statements of this section are hedged uniformly, but the classes they involve are not equally free.
	We record once which of them are already pinned down.
	\begin{itemize}
		\item $ z_3 $ and $ z'_5 $ are pinned.
		By \autoref{thm:bgk_results} the groups $ H^3(\UU^{nod}) $ and $ H^5(\UU^{nod}) $ are one-dimensional and the natural map to $ H^*(\GL_3(\C)) $ sends $ z_3 \mapsto \xi_3 $ and $ z'_5 \mapsto \xi_5 $, so that map is injective in degrees $ 3 $ and $ 5 $ and neither class admits a rescaling.

		\item $ z_5 $ is pinned.
		The group $ H^5(\UU^{nod} / \C^{\times}) $ is one-dimensional as well, and $ p^*(z_5) = z'_5 \neq 0 $, so $ p^* $ is an isomorphism in degree $ 5 $ and $ z_5 $ is the unique preimage of $ z'_5 $.

		\item $ a $ and $ a' $ are pinned.
		The generator $ a $ of $ H^*(M^{nod}) = \Q[a]/a^4 $ is free up to a scalar in \cite{BerGorKon23}, but \autoref{thm:key_map} normalises it by $ s_1 \mapsto a $.
		The class $ a' $ is then determined as $ q^*(a) $.

		\item $ z'_7 $ and $ z_7 $ are free up to a non-zero scalar.
		The natural map sends $ z'_7 \mapsto 0 $ and so pins nothing in degree $ 7 $, and $ z_7 $ inherits this freedom through $ p^*(z_7) = z'_7 $.
		It also carries an additive freedom, discussed in the proof of \autoref{thm:map_curves}.
	\end{itemize}
	Consequently every class in the bottom row of \autoref{thm:map_curves} is pinned once the scalar of $ z_7 $ has been fixed, which its proof does.
	In \autoref{thm:map_eqs} the rows $ x \mapsto z'_5 $, $ y' \mapsto 0 $ and $ z \mapsto 0 $ hold on the nose, and only the three rows involving $ z'_7 $ retain a scalar.
	In \autoref{thm:maps_curve_to_equations} the target is $ H^*(\UU^{st}) $, whose generator $ x $ is fixed once and for all below.
	Its other generators are determined only up to the change of basis that statement allows.
\end{remark}

\begin{theorem}\label{thm:map_curves}
	Under the natural map $ H^*( \UU^{st}/ \C^{\times} ) \to H^*( \UU^{nod}/ \C^{\times} ) $, the generators of the ring $ H^*(\UU^{st}/ \C^{\times}) $, possibly after a change of basis in the domain preserving the multiplication table, map as follows:
	\begin{equation*}
		{
			\begin{array}{|c|c|c|c|c|c|c|}
				\hline
				n & 2 & 7 & 7 & 9 & 12 & 14 \\
				\hline
				H^n(\UU^{st}/ \C^{\times})  & a  & k_7 & k'     & l_9    & k_{12}  & l_{14} \\
				\hline
				H^n(\UU^{nod}/ \C^{\times}) & a' & z_7 & a' z_5 & a' z_7 & z_7 z_5 & a' z_7 z_5 \\
				\hline
			\end{array}
		}
	\end{equation*}
	Each element in the top row maps to the corresponding element in the bottom row.
	Repeated degrees indicate distinct generators in the same cohomological degree.
\end{theorem}

\begin{proof}
	Recall the definitions of the generators of $ H^*(\UU^{st}/ \C^{\times}) $ from \autoref{table:cohom_UoverC_gens}.

	As in \autoref{table:IIE_inf_gens}, the page $ {}^{st}E_{\infty}^{} $ is given by \autoref{table:IIE_inf_gens_ch6}
	\begin{table}[!htbp]
		\centering
		\caption{The page $ {}^{st}E_7 = {}^{st}E_{\infty} $ in terms of generators}
		\label{table:IIE_inf_gens_ch6}
		\setlength{\tabcolsep}{4pt}
		\begin{tabular}{|r|C|C|C|C|C|C|C|C|C|}
			\hline
			& 0           & 1 & 2               & 3 & 4                                  & 5 & 6                                       & 7 & 8                   \\
			\hline
			8 &     &   &      &   & \zeta_3 \zeta_5 (33 s_1^2 - 4 s_2)         &   & \makecell{\zeta_3\zeta_5[s_1^3]\\ \zeta_3\zeta_5[s_1s_2]}  &   & \zeta_3 \zeta_5 [s_2^2]     \\
			\hline
			7 &             &   &                 &   &                                    &   &                                         &   &                     \\
			\hline
			6 &     &   &    &   &         &   &          &   &     \\
			\hline
			5 &     &   & \zeta_5 s_1         &   & \zeta_5 (s_1^2 \mod s_1^2 - 3 s_2)    &   & \zeta_5 ([s_1^3] \mod [s_1^3 - 3 s_1 s_2])                  &   &       \\
			\hline
			4 &      &   &      &   &     &   &          &   &     \\
			\hline
			3 &          &   &          &   & \zeta_3 (33 s_1^2 - 4 s_2)           &   & \makecell{\zeta_3[s_1^3]\\ \zeta_3[s_1s_2]}                 &   & \zeta_3 [s_2^2]         \\
			\hline
			2 &             &   &                 &   &                                    &   &                                         &   &                     \\
			\hline
			1 &        &   &         &   &                  &   &                &   &          \\
			\hline
			0 & 1           &   & s_1             &   & s_1^2 \mod s_1^2 - 3 s_2                        &   &                   &   &   \\
			\hline
			& 0           & 1 & 2               & 3 & 4                                  & 5 & 6                                       & 7 & 8                   \\
			\hline
		\end{tabular}
	\end{table}

	As in the proof of \cite[Lemma 31]{BerGorKon23}, the page $ {}^{nod}E^{}_{\infty} $ is given by \autoref{table:nodal_curves_gens}.
	\begin{table}[!htbp]
		\centering
		\caption{The page $ {}^{nod}E_{\infty} $ in terms of generators}
		\label{table:nodal_curves_gens}
		\begin{tabular}{|r|C|C|C|C|C|C|C|C|C|}
			\hline
			& 0       & 1 & 2           & 3 & 4                       & 5 & 6                       \\
			\hline
			8 &         &   &             &   & \zeta_3 \zeta_5 [s_1^2] &   & \zeta_3 \zeta_5 [s_1^3] \\
			\hline
			7 &         &   &             &   &                         &   &                         \\
			\hline
			6 &         &   &             &   &                         &   &                         \\
			\hline
			5 & \zeta_5 &   & \zeta_5 s_1 &   &                         &   &                         \\
			\hline
			4 &         &   &             &   &                         &   &                         \\
			\hline
			3 &         &   &             &   & \zeta_3 [s_1^2]         &   & \zeta_3 [s_1^3]         \\
			\hline
			2 &         &   &             &   &                         &   &                         \\
			\hline
			1 &         &   &             &   &                         &   &                         \\
			\hline
			0 & 1       &   & s_1         &   &                         &   &                         \\
			\hline
			& 0       & 1 & 2           & 3 & 4                       & 5 & 6                       \\
			\hline
		\end{tabular}
	\end{table}

	The induced map of spectral sequences is described as follows: it is trivial on the $ \nth{0} $ column, and on the $ \nth{0} $ row it coincides with the map in \autoref{thm:key_map}.
	On all other groups, it is determined by the tensor product decomposition.

	Recall that $ H^*(\UU^{nod}/ \C^{\times}) $ is $ \Lambda[z_5, z_7] \otimes \Q[a'] / (a'^2) $ (\autoref{thm:bgk_results}), where  $ {}^{nod}E_{\infty}^{2,0} = \langle  a' \rangle  $, $ {}^{nod}E_{\infty}^{0,5} = \langle z_5\rangle  $, \mbox{$ {}^{nod}E_{\infty}^{4,3} = \langle  z_7 \rangle  $}.

	Consider $ a \in H^2(\UU^{st} / \C^{\times}) = {}^{st}E_{\infty}^{0,2} = {}^{st}E_{2}^{0,2} $.
	It can be represented by $ s_1 \in H^2(\UU^{st} / \C^{\times}) $ which obviously maps to $ s_1 = a' \in H^2(\UU^{nod} / \C^{\times}) = {}^{nod}E_{2}^{0,2} = {}^{nod}E_{\infty}^{0,2} = H^2(\UU^{nod} / \C^{\times}) $.

	The image of $ k_7 = \zeta_3 [33 s_1^2 - 4 s_2] \in {}^{st}E_{\infty}^{4,3} \subset H^7(\UU^{st} / \C^{\times}) $ is $ 21 \zeta_3 [s_1^2] \neq 0 $, as per \autoref{thm:key_map} $ [33 s_1^2 - 4 s_2] \sim 21 [s_1^2] $.
	From \autoref{thm:bgk_results}, $ z'_7 $ is defined up to a non-zero constant.
	The relation $ p^*(z_7) = z'_7 $ therefore determines $ z_7 $ only up to that constant and up to the kernel of $ p^* $ in degree $ 7 $, which is spanned by $ a' z_5 $ because $ p^*(a') = 0 $.
	A priori, then, $ z_7 $ is free up to $ z_7 \mapsto \lambda z_7 + \mu a' z_5 $ with $ \lambda \neq 0 $.
	The additive part of this freedom is removed by the normalisation $ {}^{nod}E_{\infty}^{4,3} = \langle z_7 \rangle $ fixed above.
	Indeed, by \autoref{table:nodal_curves_gens} the only non-zero entries of $ {}^{nod}E_{\infty} $ in total degree $ 7 $ are $ {}^{nod}E_{\infty}^{2,5} $ and $ {}^{nod}E_{\infty}^{4,3} $, so the latter is the deepest non-zero step of the Leray filtration on $ H^7(\UU^{nod}/ \C^{\times}) $ and is a subgroup of it, whereas $ a' z_5 $ has its class in $ {}^{nod}E_{\infty}^{2,5} $ and does not lie in that subgroup.
	The image of $ k_7 $ does lie in it, since $ k_7 \in {}^{st}E_{\infty}^{4,3} $ and the morphism of spectral sequences preserves the filtration.
	Only the constant is left to fix.
	Alternatively, we could scale both $ k_7 $ and $ k_{12} $ by the same constant.
	As such, we can scale it so that the image of $ k_7 $ is $ z_7 = 21 \zeta_3 [s_1^2] $.

	Consider $ k' \in H^7(\UU^{st} / \C^{\times}) $ -- the second generator.
	On the level of spectral sequences, it is represented by $ \zeta_5 s_1 \in {}^{st}E_{\infty}^{2,5} = {}^{st}E_{2}^{2,5} $.
	It maps to $ \zeta_5 s_1 \in {}^{nod}E_{\infty}^{2,5} $.
	After lifting it to cohomology, we obtain a linear combination of $ a' z_5 $ and $ z_7$ in $ H^7(\UU^{nod} / \C^{\times}) $.
	After possibly replacing $ k' $ by a suitable linear combination of $ k' $ and $ k_7 $ (and scaling $ k_{12} $ correspondingly, to preserve the multiplication table), we can assume that the image of $ k' $ is $ a' z_5 $.

	For $ k_{12} \in {}^{st}E_{\infty}^{4,8} \subset H^{12}(\UU^{st} / \C^{\times}) $, similarly to the previous two cases, the image is  $ z_5 z_7 $.

	The image of $ l_9 = \zeta_3 [-9 s_1 s_2 + 17 s_3] \in {}^{st}E_{\infty}^{6,3} \subset H^9(\UU^{st} / \C^{\times}) $ is $ \frac{576}{7} \zeta_3 [s_1^3] \neq 0 $, as per \autoref{thm:key_map} $ -9 [s_1 s_2] + 17 [s_3] \sim -9 \cdot 3 a^3 + 17 \cdot \frac{45}{7} a^3 = \frac{576}{7} a^3 $.
	From the case of $ k_7 $, where $ z_7 = 21 \zeta_3 [s_1^2] $ and hence $ a' z_7 = 21 \zeta_3 [s_1^3] $, on the level of cohomology it corresponds to $ \frac{576}{7 \cdot 21} a' z_7 = \frac{192}{49} a' z_7 $.
	We can rescale $ l_9 $ by the constant factor without changing the multiplication table, so that its image is $ a' z_7 $.

	For $ l_{14} \in {}^{st}E_{\infty}^{6,8} \subset H^{14}(\UU^{st} / \C^{\times}) $, similarly to the previous case, the image is $ a' z_5 z_7 $.

	Even without the normalisation used above, the additive freedom in $ z_7 $ would leave the table unchanged.
	The rows $ a \mapsto a' $ and $ k' \mapsto a' z_5 $ do not involve $ z_7 $ at all, and for the three rows that do, the substitution $ z_7 \mapsto z_7 + \lambda a' z_5 $ gives
	\begin{equation*}
		a' (z_7 + \lambda a' z_5) = a' z_7 , \qquad (z_7 + \lambda a' z_5) z_5 = z_7 z_5 , \qquad a' (z_7 + \lambda a' z_5) z_5 = a' z_7 z_5 ,
	\end{equation*}
	since $ a'^2 = 0 $ in $ \Q[a'] / (a'^2) $ and $ z_5^2 = 0 $ in $ \Lambda[z_5, z_7] $.
	Only the row $ k_7 \mapsto z_7 $ is sensitive to the choice, and it is the row that fixes it.
\end{proof}

For the remainder of this paper, we fix the generators in $ H^*(\UU^{st}/ \C^{\times}) $ obtained after the change of basis introduced in the proof of \autoref{thm:map_curves}.

We now determine the map {\boldmath $ H^*(\UU^{st} / \C^{\times}) \to H^*(\UU^{st}) $}.

As in the previous case, we fix in the proof a choice of generators in the target compatible with the multiplicative structure.
The one exception is $ x $, which we fix here once and for all: it is the class corresponding to $ \xi_5 $ under the edge isomorphism $ H^5(\UU^{st}) = {}^{G}E^{0,5}_{\infty} = H^5(\GL_3(\C)) $, as in \autoref{table:cohom_U_gens}.
The changes of basis and rescalings in the proofs that follow apply to the other generators only, so that \autoref{thm:map_orbit_gl} holds for this $ x $ on the nose and not merely up to a scalar.

\begin{theorem}\label{thm:maps_curve_to_equations}
	The generators of the ring $ H^*(\UU^{st}/ \C^{\times}) $, possibly after a change of basis in the target that preserves the multiplication table and leaves $ x $ unchanged, map as follows:
	\begin{equation*}
		{
			\begin{array}{|c|c|c|c|c|c|c|}
				\hline
				n & 2 & 7 & 7 & 9 & 12 & 14 \\
				\hline
				H^n(\UU^{st}/ \C^{\times}) & a & k_7 & k' & l_9 & k_{12} & l_{14} \\
				\hline
				H^n(\UU^{st})              & 0 & y   & y' & z   & e      & xz     \\
				\hline
			\end{array}
		}
	\end{equation*}
\end{theorem}

\begin{proof}
	Let $ E_* $ denote the Leray spectral sequence associated with
	\begin{equation*}
		\C^{\times} \to \UU^{st} \to \UU^{st} / \C^{\times}.
	\end{equation*}

	In $ E^{}_{*} $, the $\nth{0}$ row is the cohomology of the base, and the $\nth{1}$ row is given by $ E_2^{pq} = E_2^{p0} \otimes E_2^{0q} $, where \mbox{$ E_2^{0*} = H^*(\C^{\times}) = [
	\overset{0}{\Q(0)},
	\overset{1}{\Q(-1)}
	] $}.
	Thus the page $ E_2 $ is given by
	\begin{table}[H]
		\centering
		\caption{The page $ {}^{}E_{2} $ in terms of generators}
		\footnotesize
		\setlength{\tabcolsep}{3pt}
		\begin{tabular}{|r|*{17}{>{\centering\arraybackslash}c|}}
			\hline
			1 & $c$ &   & $ca$ &   & $ca^2$ &   &   & $ck_7, ck'$ &   & $cl_9, cak_7, cak'$ &    & $ca^2k_7, ca^2k'$ & $ck_{12}$ &    & $cak_{12}, cl_{14}$ &    & $ca^2k_{12}$ \\ \hline
			0 & $1$ &   & $a$  &   & $a^2$  &   &   & $k_7, k'$   &   & $l_9, ak_7, ak'$    &    & $a^2k_7, a^2k'$   & $k_{12}$  &    & $ak_{12}, l_{14}$   &    & $a^2k_{12}$  \\ \hline
			& 0   & 1 & 2    & 3 & 4      & 5 & 6 & 7           & 8 & 9                   & 10 & 11                & 12        & 13 & 14                  & 15 & 16           \\ \hline
		\end{tabular}
	\end{table}

	Since $ H^1(\UU^{st}) = 0 $, the differential $ \dif_2^{0,1} $ is an isomorphism.
	Since $ H^3(\UU^{st}) = 0 $, $ \dif_2^{2,1} $ is an isomorphism.
	Since $ H^8(\UU^{st}) = 0 $, $ \dif_2^{7,1} $ is injective.
	Since $ H^{10}(\UU^{st}) = \Q $, $ \dif_2^{9,1} $ is surjective.
	Since $ H^{13}(\UU^{st}) = 0 $, $ \dif_2^{12,1} $ is injective.
	Since $ H^{15}(\UU^{st}) = \Q $, $ \dif_2^{14,1} $ is surjective.

	Thus the page $ E_{\infty} $ is given by
	\begin{table}[H]
		\centering
		\caption{The page $ {}^{}E_{\infty} $ in terms of generators}
		\footnotesize
		\setlength{\tabcolsep}{4pt}
		\begin{tabular}{|r|*{17}{>{\centering\arraybackslash}c|}}
			\hline
			1 &     &   &   &   & $ca^2$ &   &   &           &   & $cl_9$ &    & $ca^2k_7, ca^2k'$ &          &    & $cl_{14}$ &    & $ca^2k_{12}$ \\ \hline
			0 & $1$ &   &   &   &        &   &   & $k_7, k'$ &   & $l_9$  &    &                   & $k_{12}$ &    & $l_{14}$  &    &              \\ \hline
			& 0   & 1 & 2 & 3 & 4      & 5 & 6 & 7         & 8 & 9      & 10 & 11                & 12       & 13 & 14        & 15 & 16           \\ \hline
		\end{tabular}
	\end{table}

	By \autoref{lem:cohom_base_vs_totsp}, the class $ a $ maps to $ 0 $, as do all its multiples, while the remaining generators of $ H^*(\UU^{st}/ \C^{\times}) $ map to non-zero classes in $ H^*(\UU^{st}) $.

	A change of basis in $ H^i(\UU^{st}) $ for $ i \neq 12 $ preserves the multiplication table, and we may therefore take the images of the generators of $ H^i(\UU^{st}/ \C^{\times}) $ as generators of $ H^i(\UU^{st})  $, $ i \neq 12 $.
	In particular, we take images of $ k_7 $ and $ k' $ as $ y $ and $ y' $, respectively.

	For $ i = 12 $, the image of $ k_{12} $ is linearly independent with $ xy $ and $ xy' $ (in the table above, $ x $ corresponds to $ ca^2 $).
	Thus, we may take the image of $ k_{12} $ as $ e $.
\end{proof}
For the remainder of this paper, we fix the generators obtained after the change of basis introduced in the proof above.

We describe the map {\boldmath $ H^*(\UU^{st}) \to H^*(\UU^{nod}) $} next.
Let $ {}^{st}E_r^{} $ denote the Leray spectral sequence associated with the quotient map
\begin{equation*}
	\UU^{st} \longrightarrow \UU^{st} / \GL_3(\C) = M^{st} ,
\end{equation*}
and similarly for $ {}^{nod}E_r^{} $.
By \cite[Corollary A.1]{BerGorKon23}, we have
\begin{align*}
	{}^{st}E_2^{}  & = H^*(\GL_3(\C)) \otimes H^*(M^{st}),   \\
	{}^{nod}E_2^{} & = H^*(\GL_3(\C)) \otimes H^*(M^{nod}) .
\end{align*}
The morphism of the underlying spaces induces, by functoriality, a morphism of Leray spectral sequences $ {}^{st}E_r \to {}^{nod}E_r $, which can be computed using the map in \autoref{thm:key_map}.
The induced morphism of spectral sequences yields the morphism of cohomology rings $ H^*(\UU^{st}) \to H^*(\UU^{nod}) $.

We determine this map explicitly in terms of multiplicative generators.
As the generator $ t \in H^*(\UU^{st}) $ is not uniquely determined, we fix in the proof a choice compatible with the multiplicative structure.

\begin{theorem}\label{thm:map_eqs}
	The generators of the ring $ H^*(\UU^{st}) $, possibly after rescaling each generator other than $ x $, map as in the following table.
	\begin{equation*}
		{
			\begin{array}{|c|c|c|c|c|c|c|}
				\hline
				n & 5 & 7 & 7 & 9 & 10 & 12 \\
				\hline
				H^n(\UU^{st})  & x    & y    & y' & z & t        & e         \\
				\hline
				H^n(\UU^{nod}) & z'_5 & z'_7 & 0  & 0 & z_3 z'_7 & z'_5 z'_7 \\
				\hline
			\end{array}
		}
	\end{equation*}
\end{theorem}

\begin{proof}
	As in \autoref{table:GE_inf_gens}, the page $ {}^{st}E^{}_{5} = {}^{st}E^{}_{\infty} $ is given by \autoref{table:GE_inf_gens_ch6}.
	\begin{table}[!htbp]
		\centering
		\caption{The page ${}^{st}E^{}_{\infty}$ in terms of generators}
		\label{table:GE_inf_gens_ch6}
		\begin{tabular}{|r|C|C|C|C|C|C|C|C|C|}
			\hline
			& 0     & 1 & 2 & 3 & 4                 & 5 & 6                                         & 7 & 8                         \\
			\hline
			9 &       &   &   &   &                   &   & \xi_1 \xi_3 \xi_5 [51 s_1^3 - 25 s_1 s_2] &   & \xi_1 \xi_3 \xi_5 [s_2^2] \\
			\hline
			8 &       &   &   &   & \xi_3 \xi_5 [s_2] &   &                                           &   &                           \\
			\hline
			7 &       &   &   &   &                   &   &                                           &   &                           \\
			\hline
			6 &       &   &   &   &                   &   & \xi_1 \xi_5 [51 s_1^3 - 25 s_1 s_2]       &   & \xi_1 \xi_5 [s_2^2]       \\
			\hline
			5 & \xi_5 &   &   &   &                   &   &                                           &   &                           \\
			\hline
			4 &       &   &   &   &                   &   & \xi_1 \xi_3 [51 s_1^3 - 25 s_1 s_2]       &   & \xi_1 \xi_3 [s_2^2]       \\
			\hline
			3 &       &   &   &   & \xi_3 [s_2]       &   &                                           &   &                           \\
			\hline
			2 &       &   &   &   &                   &   &                                           &   &                           \\
			\hline
			1 &       &   &   &   &                   &   & \xi_1 [51 s_1^3 - 25 s_1 s_2]             &   & \xi_1 [s_2^2]             \\
			\hline
			0 & 1     &   &   &   &                   &   &                                           &   &                           \\
			\hline
			& 0     & 1 & 2 & 3 & 4                 & 5 & 6                                         & 7 & 8                         \\
			\hline
		\end{tabular}
	\end{table}

	As in the proof of \cite[Lemma 30]{BerGorKon23}, the page $ {}^{nod}E^{}_{3} = {}^{nod}E^{}_{\infty} $ is given by \autoref{table:nodal_eqs_gens}.
	\begin{table}[!htbp]
		\centering
		\caption{The page $  {}^{nod}E_{3} = {}^{nod}E_{\infty} $ in terms of generators}
		\label{table:nodal_eqs_gens}
		\begin{tabular}{|r|C|C|C|C|C|C|C|C|C|}
			\hline
			& 0           & 1 & 2 & 3 & 4 & 5 & 6                         \\
			\hline
			9 &             &   &   &   &   &   & \xi_1 \xi_3 \xi_5 [s_1^3] \\
			\hline
			8 & \xi_3 \xi_5 &   &   &   &   &   &                           \\
			\hline
			7 &             &   &   &   &   &   &                           \\
			\hline
			6 &             &   &   &   &   &   & \xi_1 \xi_5 [s_1^3]       \\
			\hline
			5 & \xi_5       &   &   &   &   &   &                           \\
			\hline
			4 &             &   &   &   &   &   & \xi_1 \xi_3 [s_1^3]       \\
			\hline
			3 & \xi_3       &   &   &   &   &   &                           \\
			\hline
			2 &             &   &   &   &   &   &                           \\
			\hline
			1 &             &   &   &   &   &   & \xi_1 [s_1^3]             \\
			\hline
			0 & 1           &   &   &   &   &   &                           \\
			\hline
			& 0           & 1 & 2 & 3 & 4 & 5 & 6                         \\
			\hline
		\end{tabular}
	\end{table}

	By \autoref{thm:bgk_results}, we have $ H^*(\UU^{nod}) = \Lambda[z_3, z'_5, z'_7] $.

	The element
	\[
	x = \xi_5 \in H^5(\UU^{st}) = {}^{st}E_{\infty}^{0,5} = {}^{st}E_{2}^{0,5} = H^5(\GL_3(\C))
	\]
	maps to
	\[
	\xi_5 \in H^5(\UU^{nod}) = {}^{nod}E_{\infty}^{0,5} = {}^{nod}E_{2}^{0,5} = H^5(\GL_3(\C)) .
	\]
	The identification $ H^5(\UU^{nod}) = H^5(\GL_3(\C)) $ used here is the edge map of the Leray spectral sequence, which is the pullback along an orbit map, that is, the natural map of \autoref{thm:bgk_results}.
	That theorem normalises $ z'_5 $ by $ z'_5 \mapsto \xi_5 $, so $ z'_5 $ is precisely the class just obtained, and $ x \mapsto z'_5 $ holds on the nose without any rescaling.

	The element
	\begin{equation*}
		t \in H^{10}(\UU^{st}) = {}^{st}E_{\infty}^{6,4} = {}^{st}E_{3}^{6,4} = \ker (\dif_2^{6,4}) \subset {}^{st}E_{2}^{6,4} = H^4(\GL_3(\C)) \otimes H^6(M^{st})
	\end{equation*}
	is represented by $ \xi_1 \xi_3 [51 s_1^3 - 25 s_1 s_2] $, which maps to $ -24 \xi_1 \xi_3[s_1^3] $ by \autoref{thm:key_map}.
	After possibly rescaling $ t $, we may assume that its image is $ z_3 z'_7 $.

	The images of the remaining generators follow from the commutativity of the diagram introduced at the beginning of \autoref{sec:maps} together with \autoref{thm:maps_curve_to_equations}.
\end{proof}

As a consistency check, one can verify that the induced morphism of rings is compatible with the multiplicative structures of both rings.

\subsection{Orbit maps}

\begin{theorem}\label{thm:map_orbit_gl}
	Under the orbit map, the generators of $ H^*(\UU^{st}) \to H^*(\GL_3(\C)) $ map as in the following table.
	\begin{equation*}
		{
			\begin{array}{|c|c|c|c|c|c|c|}
				\hline
				n & 5 & 7 & 7 & 9 & 10 & 12 \\
				\hline
				H^n(\UU^{st})    & x     & y & y' & z & t  & e \\
				\hline
				H^n(\GL_3(\C)) & \xi_5 & 0 & 0  & 0 & 0  & 0 \\
				\hline
			\end{array}
		}
	\end{equation*}
\end{theorem}

\begin{proof}
	In the diagrams below, the maps of spaces on the left induce the maps of rings on the right.
	\begin{equation*}
		\begin{tikzcd}
			& \UU^{st}             &          &                & H^*(\UU^{st}) \arrow[ld] \arrow[dd] \\
			\GL_3(\C) \arrow[ru] \arrow[rd] &                    & \implies & H^*(\GL_3(\C)) &                                   \\
			& \UU^{nod} \arrow[uu] &          &                & H^*(\UU^{nod}) \arrow[lu]
		\end{tikzcd}
	\end{equation*}
	By commutativity, \mbox{$ H^*(\UU^{st}) \ni x \mapsto \xi_5 \in H^*(\GL_3(\C)) $} is the only positive-degree generator of $ H^*(\UU^{st}) $ that does not map to zero.

	Alternatively, this can be derived from \autoref{table:GE_inf_gens_ch6}.
\end{proof}

\begin{theorem}\label{thm:map_orbit_pgl}
	Under the orbit map $ H^*(\UU^{st} / \C^{\times}) \to H^*(\PGL_3(\C)) $, all generators of the ring $ H^*(\UU^{st} / \C^{\times}) $ map to zero.
\end{theorem}

\begin{proof}
	This follows from \autoref{table:IIE_inf_gens_ch6}.
\end{proof}

\section*{Acknowledgements}

MD was partially funded by the Deutsche Forschungsgemeinschaft (DFG, German Research Foundation) under Germany's Excellence Strategy -- The Berlin Mathematics Research Center MATH+ (EXC-2046/2, project ID: 390685689).

\section*{Tool use disclosure}

AI tools (specifically, Claude models Opus and Fable) were used in the preparation of this paper for proofreading and drafting some parts of the document.
We subsequently re-checked and edited these parts, and accept full responsibility for the correctness of all results presented in this paper.

Where indicated, the computer algebra computations use SageMath \cite{sage}, with the code in \cite{github_calc}.

\appendix

\section{Homotopy (Borel) quotient}

Let $ G $ be a group acting on a space $ Y $.
Consider the \emph{homotopy quotient} \mbox{$ Y_{hG} \coloneq (Y \times EG) / G $}.
Here, $ EG $ is the \emph{universal $ G $-bundle}.
The group $ G $ acts on the product via \mbox{$ g . (y,e) \coloneq (gy, eg^{-1}) $}, where the action of $ G $ on $ EG $ is free and proper, as in the definition of the \emph{classifying space $ BG = EG / G $}.

Consider the fibration $ Y_{hG} \to EG / G$.
The fibre over the class of an element $ b \in EG $ is isomorphic to $ Y / G_b = Y $, since the action of $ G $ on $ EG $ is free and hence the stabiliser $ G_b $ is trivial.

Thus we have a fibre bundle
\begin{equation*}
	Y \to Y_{hG} \to BG
\end{equation*}

If the group $ G $ is path-connected, then the associated spectral sequence $ E^{pq}_{*} \implies H^{p+q}(Y_{hG}) $ converges to the cohomology of $ Y_{hG} $, and its second page is given by $ E^{pq}_{2} = H^{p}(BG; H^{q}(Y; R)) $.

For more details, see \cite[Section A.3]{BerGorKon23}.

\section{Fibre bundles and quotient maps}

We want to use the following classical result.
\begin{lemma}\label{lem:cohom_base_vs_totsp}
	Let $ F \to E \to B $ be a homologically simple fibre bundle (e.g. the base space $ B $ is simply connected) with path-connected fibre and base.
	Then the cohomology map induced by the bundle projection coincides with the composition
	\begin{equation*}
		\begin{tikzcd}
			H^p(B; H^0(F)) \arrow[d, equal] & H^p(B) \arrow[r] \arrow[l, equal] & H^p(E)                          \\
			E_2^{p0} \arrow[rr, two heads]                &                                                 & E_{\infty}^{p0} \arrow[u, hook]
		\end{tikzcd}
	\end{equation*}
\end{lemma}

\begin{proof}
	See e.g. \cite[Section 23.3]{fomenko2016homotopical}.
\end{proof}

The result is stated for homologically simple fibre bundles, but we want to apply it to quotient maps $ \UU \to \UU / G $ satisfying the conditions of \cite[Corollary A.1]{BerGorKon23}.
Indeed, these conditions, like the condition on a fibre bundle to be homologically simple, ensure that higher direct images of constant sheaves remain constant.
The latter is the fundamental reason underlying many important properties of the associated Leray spectral sequences.
This observation extends to other classical results in a similar manner.

\begin{lemma}
	\label{lem:prod_fibn}
	Let topological group $ G $ act continuously on $ X $ and $ Y $, and suppose that the action on $ X $ is free.
	If $ X \to X / G $ is a locally trivial fibration, then $ X \times Y \to (X \times Y) / G $ is also a locally trivial fibration, where the action on the product $ X \times Y $ is induced by the actions on $ X $ and $ Y $.
\end{lemma}

\begin{proof}
	To prove the lemma, first, consider the case $X = G \times X'$, where the action on $X'$ is trivial and the action on $G$ is by multiplication: $h.(g,x')=(hg,x')$.

	We construct the action on $ X \times Y $ via a $ G$-equivariant homeomorphism \mbox{$ X \times Y \cong^G G \times X' \times Y $}, where the action on the right $Y$ is trivial.

	The map \mbox{$ G \times X' \times Y \to X \times Y \colon (g, x', y) \mapsto (g, x', gy)$} is a $G$-equivariant homeomorphism.
	Its inverse is given by \mbox{$ X \times Y \to G \times X' \times Y \colon (g, x', y) \mapsto (g, x', g^{-1}y)$}.
	It is enough to check $G$-equivariance in just one direction.
	For an element $ h \in G$,
	\[
	\begin{tikzcd}
		G \times X' \times Y                             & X \times Y                     \\
		{(g,x',y)} \arrow[d, maps to] \arrow[r, maps to] & {(g,x',gy)} \arrow[d, maps to] \\
		{(hg,x',gy)} \arrow[r, maps to]                  & {(hg,x',hgy)}
	\end{tikzcd}
	\]
	Next, we tackle the case of a general space $X$.
	By assumption, the map $ \pi \colon X \to X/G $ is a locally trivial fibration.
	Hence, for every point $ \overline{x} \in X/G $, there exists an open neighborhood $ U \subset X/G $ and a $G$-equivariant homeomorphism
	$
	\varphi \colon \pi^{-1}(U) \xrightarrow{\ \cong\ } G \times U,
	$
	where $G$ acts on itself by left multiplication and trivially on $U$.

	Consider now the restriction of the projection
	$
	\pi_{X \times Y} \colon X \times Y \to (X \times Y)/G
	$
	to \mbox{$ \pi^{-1}(U) \times Y \subset X \times Y $}.
	Using the equivariant trivialization $ \varphi $, we obtain a $G$-equivariant homeomorphism
	\[
	\pi^{-1}(U) \times Y \xrightarrow{\ \cong\ } (G \times U) \times Y = G \times U \times Y,
	\]
	where the action of $G$ on the right-hand side is given by left multiplication on the first factor and trivially on $U \times Y$, after applying the equivariant identification constructed in the first part of the proof.

	By the special case already treated, the quotient map
	$
	G \times U \times Y \longrightarrow (G \times U \times Y)/G
	$
	is a locally trivial fibration, and its quotient is naturally homeomorphic to $ U \times Y $.
	Indeed, the quotient identifies the $G$-factor, yielding
	$
	(G \times U \times Y)/G \cong U \times Y.
	$

	Transporting this structure back along the above equivariant homeomorphisms, we conclude that
	$
	\pi_{X \times Y}^{-1}(V) \to V
	$
	is a trivial fibration over $ V \coloneq (X \times Y)/G|_{\pi^{-1}(U) \times Y} \cong U \times Y $.

	Since $ X/G $ is covered by such open sets $U$, it follows that $ X \times Y \to (X \times Y)/G $ is locally trivial.
	This completes the proof.
\end{proof}

\printbibliography

\end{document}